\documentclass[11pt,reqno,a4paper]{amsart}
\usepackage[T1]{fontenc}
\usepackage{lmodern,amsmath,amssymb,amsthm,mathtools,microtype}
\usepackage[margin=1.05in]{geometry}
\ifdefined\pdfglyphtounicode
  \InputIfFileExists{glyphtounicode-cmex.tex}{}{}
\fi
\usepackage[hidelinks]{hyperref}
\hypersetup{pdftitle={A sharp bound for the second Robin eigenvalue in simply connected space forms}}
\newtheorem{theorem}{Theorem}[section]
\newtheorem{lemma}[theorem]{Lemma}
\newtheorem{conjecture}{Conjecture}[section]
\newtheorem{corollary}[theorem]{Corollary}
\newtheorem{remark}[theorem]{Remark}
\newtheorem{definition}[theorem]{Definition}
\newtheorem{question}{Question}[section]
\numberwithin{equation}{section}
\author{Daguang Chen}
\email{dgchen@tsinghua.edu.cn}
\author{Guotao Huang}
\email{hgt26@mails.tsinghua.edu.cn}

\address{Department of Mathematical Sciences, Tsinghua University, Beijing 100084, P. R. China.}
\thanks{The authors were supported by  NSFC-FWO W2521103.}
\date{\today}

\begin{document}
\begin{abstract}
We study a perimeter-normalized comparison for the second Robin eigenvalue of outward-minimizing domains
in simply connected space forms $M_K^n$. In Euclidean
and hyperbolic space, if \(\Omega\) is a bounded connected
outward-minimizing Lipschitz domain and \(B_R\) is a geodesic ball of
the same volume, then
\[
  \lambda_2\!\left(\Omega;-\alpha\frac{P(B_R)}{P(\Omega)}\right)
  \le \lambda_2(B_R;-\alpha),
  \qquad 0\le\alpha\le\sigma_1(B_R),
\]
where \(P\) denotes the perimeter and \(\sigma_1\) denotes the first positive
Steklov eigenvalue.
In particular, since every bounded convex domain in
Euclidean space is outward minimizing, our result resolves the Conjecture $1$ 
of Freitas and Laugesen \cite{FL20} that balls maximize the scale-invariant second
Robin eigenvalue \[
\lambda_2\left(\Omega;\tau \frac{|\Omega|^{1-2/n}}{P(\Omega)}\right)|\Omega|^{2/n},\qquad -n\omega_n^{2/n}\le \tau \le0
\]
among bounded connected convex domains, where \(\omega_n\) is the volume of the Euclidean unit ball.

On the unit sphere $\mathbb S^n$, $n\ge3$, there exists $\rho_n>0$
depending only on $n$ such that, for $R<\rho_n$, the same comparison
holds for convex domains and, more generally, for all Lipschitz domains satisfying \eqref{outward minimizing in hemi-sphere}. In each case, equality holds if and only if \(\Omega\) is a
geodesic ball.

On $\mathbb{S}^2$, we determine the sharp threshold radius $R_\alpha$
for spherical cap maximization. For
$0<\alpha<\sigma_1(B_R)$, the cap $B_R$ uniquely maximizes the
perimeter-normalized second Robin eigenvalue among
simply connected Lipschitz domains of the same area precisely when
$R\le R_\alpha$. For $R\in (R_\alpha,\pi)$, we construct arbitrarily small
smooth area-preserving perturbations that strictly increase the eigenvalue, thereby resolving Laugesen's question \cite[p.~2067]{Lau23} about the
optimality of the cap when its second Robin eigenspace is purely radial.

\end{abstract}
\title[The second Robin eigenvalue in space forms]{A sharp bound for the second Robin eigenvalue in simply connected space forms}
\date{}
\maketitle
\markboth{DAGUANG CHEN AND GUOTAO HUANG}{ THE SECOND ROBIN EIGENVALUE ON SPACE FORMS }

\section{Introduction}
Let $(M_K^n,g)$ be 
the simply connected space form
of dimension $n\ge 2$ with constant sectional curvature $K$, i.e. $M_K^n$  is  Euclidean space $\mathbb{R}^n$ for $K=0,$  the unit sphere $\mathbb{S}^n$ for $K=1$ or hyperbolic space $\mathbb{H}^n$ for $K=-1.$  Let $\Omega\subset M_K^n$ be a bounded
connected Lipschitz domain. For $\beta\in\mathbb{R}$, consider the Robin 
eigenvalue problem
\begin{equation}\label{eq:robin}
\begin{cases}
-\Delta u = \lambda u & \text{in } \Omega,\\
\partial_\nu u + \beta u = 0 & \text{on } \partial\Omega,
\end{cases}
\end{equation}
where $\nu$ is the outward unit normal.
Robin eigenvalues form a discrete sequence
\[
 \lambda_1(\Omega;\beta)<\lambda_2(\Omega;\beta)
 \le\lambda_3(\Omega;\beta)\le\cdots\longrightarrow+\infty.
\]
For each $k\ge1$, the $k$th eigenvalue is characterized by
\begin{equation}\label{eq:minmax}
 \lambda_k(\Omega;\beta)=
 \min_{\substack{V\subset H^1(\Omega)\\ \dim V=k}}
 \max_{0\ne u\in V}
 \frac{\displaystyle\int_\Omega |\nabla u|_g^2\,dV_g
             +\beta\int_{\partial\Omega} u^2\,dS_g}
      {\displaystyle\int_\Omega u^2\,dV_g}.
\end{equation}

The ball maximizes the first positive Neumann eigenvalue at fixed Euclidean
volume. Szeg\H{o} \cite{Sz54} proved the planar result for simply connected
domains, and Weinberger \cite{Wg56} proved it in all dimensions. Weinstock
\cite{Ws54} proved that the disk maximizes the first positive Steklov eigenvalue
among simply connected plane domains of fixed perimeter. For a common Robin
coefficient, Freitas and Laugesen \cite[Theorem~A]{FL21} proved
$\lambda_2(\Omega;\beta)\le\lambda_2(B_R;\beta)$ for an equal-volume Euclidean
ball and $-(n+1)/(nR)\le\beta\le0$. Li, Wang, and Wu
\cite[Theorem~1.3]{LWW23} proved the common-coefficient comparison in simply
connected space forms of nonpositive curvature for $-\sigma_1(B_R)\le\beta\le0$.
At the Steklov cases, Gao, Wei, and Zhou
\cite{GWZ26} proved sharp inequalities for smooth outward-minimizing domains
in $\mathbb R^n$ and $\mathbb H^n$, $n\ge3$, by weak inverse mean curvature
flow. Freitas and Laugesen connected the planar inequalities of Szegő and Weinstock through the Robin
problem. For a simply connected planar Jordan--Lipschitz domain $\Omega$,
they proved that the disk maximizes $|\Omega|\lambda_2(\Omega;\alpha/P(\Omega))$
for $-2\pi\le \alpha\le2\pi$ \cite[Theorem~B]{FL20}, where  $P(\Omega)$ denotes the perimeter of $\Omega$.

Langford and Laugesen \cite[Theorems~1.1 and~3.1]{LL25} proved that
if $\Omega$ is a bounded simply connected Lipschitz domain in
$M_K^2$ $(K=1$ or $-1)$ and $B_R\subset M_K^2$ is a geodesic disk
of the same area, then
\[
  \lambda_2\!\left(\Omega;-\alpha
    \frac{P( B_R)}{P(\Omega)}\right)
  \le \lambda_2(B_R;-\alpha)
\]
for every $0\le\alpha\le\sigma_1(B_R)$, with $R>0$ arbitrary in
$\mathbb H^2$ and $0<R\le\Theta_2$ in $\mathbb S^2$, where
$\Theta_2\simeq0.70\pi$.

On the unit sphere $\mathbb{S}^2$, Provenzano and Savo \cite[Theorem~1.1]{PS26} proved the Neumann comparison among simply connected domains of every prescribed area in $(0,4\pi)$, with equality precisely for spherical caps. At the Steklov endpoint, Langford and Laugesen \cite[Section~5, (16)]{LL25} obtained the comparison for the same range of areas. 

For higher dimensions, Freitas
and Laugesen proposed the following conjecture
 \cite[Conjecture~1]{FL20}, also stated in
\cite[Conjecture~E]{Lau19}.

\begin{conjecture}\label{conj1}
The ball maximises the scale invariant quantity
\begin{equation}\label{eq:conjecture}
  \lambda_2\left(\Omega;\tau \frac{|\Omega|^{1-2/n}}{P(\Omega)}\right)|\Omega|^{2/n}
\end{equation}
among all convex bounded domains in $\mathbb R^n$, when
$\tau\in[-P(\mathbb B)/|\mathbb B|^{1-2/n},0]$, where $\mathbb{B}$ is the unit sphere in $\mathbb{R}^n$.

Consequently, $\lambda_2(\Omega;\tau)\le\lambda_2(B_R;\tau)$ for all
$\tau\in[-1/R,0]$, where $B_R$ is a ball having the same volume as
$\Omega$.
\end{conjecture}

In dimension two, Laugesen \cite[p.~2067]{Lau23} posed the following question about maximizing
the perimeter-normalized second Robin eigenvalue among simply connected domains of fixed
area. We reformulate the following question

\begin{question}\label{ques:laugesen-radial}
Fix $\beta\in\mathbb R$ and let $B_R\subset\mathbb S^2$ be a spherical cap.
Suppose that the eigenspace corresponding to
$\lambda_2(B_R,\beta/P(B_R))$ is purely radial. Does the inequality
\[
 \lambda_2\!\left(\Omega,\frac{\beta}{P(\Omega)}\right)
 \le \lambda_2\!\left(B_R,\frac{\beta}{P(B_R)}\right)
\]
hold for every simply connected Lipschitz domain $\Omega\subset\mathbb S^2$
of the same area as $B_R$?
\end{question}

To formulate our results more precisely, we recall the definition of perimeter. For a
measurable set $E\subset M_K^n$, its perimeter is
\[
 P(E)=\sup\left\{\int_E\operatorname{div}_g X\,dV_g:
                 X\in C_c^1(TM_K^n),\ |X|_g\le1\right\}.
\]
For a Lipschitz domain, $P(\Omega)=|\partial\Omega|$.

In $M_K^n\ (K\leq 0)$, a bounded set $\Omega$ of finite perimeter is
\emph{outward minimizing} if $P(\Omega)\le P(F)$ for every bounded
finite-perimeter set $F$ that contains $\Omega$ up to measure zero. In
$\mathbb R^n$, smooth bounded strictly star-shaped mean-convex domains are
outward minimizing \cite[Proposition~3.9]{FM22}. Each bounded Euclidean
convex domain is also outward minimizing \cite[Lemma~3.5]{BT15}.

Throughout this paper, let $B_R$ denote a geodesic ball in $M_K^n$ with
$|B_R|=|\Omega|$. Write $\sigma_1(\Omega)$ for the first positive Steklov
eigenvalue on $\Omega$.

In the first part of our paper, we resolve Conjecture~\ref{conj1}. We also establish the corresponding comparison in hyperbolic space.

\begin{theorem}\label{thm:main K<0}
Suppose that $\Omega$ is Lipschitz and outward-minimizing in
$M_K^n \ (K\leq 0)$. Then, for every $\alpha\in[0,\sigma_1(B_R)]$,
\begin{equation}\label{eq:main}
  \lambda_2\!\left(\Omega;-\alpha\frac{P(B_R)}{P(\Omega)}\right)
  \le \lambda_2(B_R;-\alpha).
\end{equation}
For each such $\alpha$, equality in \eqref{eq:main} holds if and only if $\Omega$ is a
geodesic ball.
\end{theorem}

Every bounded convex domain in $\mathbb{R}^n$ has Lipschitz boundary
\cite[Chapter~2, Lemma~1.12]{Sim14}.
Convexity also implies that $\Omega$ is outward minimizing \cite[Lemma~3.5]{BT15}. 
Let
$\tau=-\alpha n\omega_n^{2/n}R, 
$ we obtain
\begin{corollary}\label{cor:convex}
Conjecture~\ref{conj1} holds.
\end{corollary}

We now turn to the case $K>0,$  beginning with dimensions $n\ge3$. 
\begin{definition}
A domain $\Omega\subset M_K^n$ is \emph{convex}
if any two points of $\Omega$ can be joined by a minimizing geodesic
segment contained in $\Omega$.
\end{definition}

For convex domains, we obtain the following spherical analogue of
Theorem~\ref{thm:main K<0} when the equal-volume ball is sufficiently small.

\begin{theorem}\label{thm:spherical}
Suppose that  $\Omega$ is  convex in $\mathbb{S}^n$ $(n\ge 3)$. There exists a constant
$\rho_n\in(0,\pi/2)$, depending only on $n$, such that if
$R<\rho_n$, then for every
$\alpha\in[0,\sigma_1(B_R)]$, \[
\lambda_2\!\left(\Omega;-\alpha\frac{P(B_R)}{P(\Omega)}\right)
  \le \lambda_2(B_R;-\alpha).\] For each such $\alpha$, equality
holds if and only if $\Omega$ is a geodesic ball.
\end{theorem}

\smallskip
\begin{remark}
In fact, the conclusion of Theorem~\ref{thm:spherical} holds for a broader class of domains. 
That is, 
Theorem~\ref{thm:spherical}  holds for
every Lipschitz domain $\Omega$ contained in an open hemisphere $\mathbb{S}^n_+$ such that
\begin{equation}
\label{outward minimizing in hemi-sphere}
    P(\Omega)\le P(F)
  \qquad\text{whenever }\quad
  \Omega\subset F,\quad F\setminus\Omega\Subset \mathbb{S}^n_+ 
\end{equation}
where $F$ ranges over sets of finite perimeter and the inclusions are
understood up to a set of measure zero. This condition is the one used in the definition of  a \emph{minimizing hull relative to an open set} \cite{HI01}.

Every proper convex domain lies in an open hemisphere $\mathbb{S}^n_+$
and satisfies the hypothesis \eqref{outward minimizing in hemi-sphere}. Indeed, for almost every
great circle meeting $\Omega$, its intersection with $\Omega$ is a single
arc. The slice of $F$ contains this arc up to a set of length zero and
has length zero in the opposite hemisphere, so its one-dimensional
perimeter is at least 2. Integrating over great circles gives
$P(\Omega)\le P(F)$ by the spherical Crofton formula
\cite[\S~7]{Bro66}. Thus it suffices to prove the comparison and its
equality characterization for domains satisfying the condition~\eqref{outward minimizing in hemi-sphere}.
\end{remark}

In the second part of the paper, we resolve  Laugesen's
Question~\ref{ques:laugesen-radial} and determine the sharp threshold
radius $R_\alpha$ for the cap to maximize this eigenvalue at fixed area.

Let $\Omega\subset\mathbb S^2$ be a simply connected Lipschitz domain,
and let $B_R$ be the spherical cap of the same area. Applying
\cite[Theorem~1.1]{LL25} to the spherical part of set~$\mathrm{I}$
in \cite[Theorem~3.1]{LL25}, Langford and Laugesen obtained
\[
 \lambda_2\!\left(\Omega;-\alpha\frac{P(B_R)}{P(\Omega)}\right)
 \le \lambda_2(B_R;-\alpha)
 \qquad\text{for all } 0\le\alpha\le\sigma_1(B_R)=\frac{1}{\sin R}
\]
whenever $0<R\le\Theta_2$, where $\Theta_2\simeq0.70\pi$  is determined by
$\lambda_2(B_{\Theta_2};0)=1/\sin^2\Theta_2$. Langford and Laugesen \cite[Section 6 and Figure 4]{LL25} observed numerically that for spherical caps covering almost the entire sphere, the second Robin eigenfunction can be purely radial for a certain interval of negative Robin parameters. 
Laugesen \cite[p.~2067]{Lau23} asked whether the cap still maximizes the second Robin
eigenvalue when its second eigenspace is purely radial. The following theorem answers this question
and determines the transition radius for each $\alpha>0$.

For $\alpha\ge0$, consider the Robin eigenvalue problem $-\Delta u=\lambda u$ in
$B_R$ with $\partial_\nu u-\alpha u=0$ on $\partial B_R$. In geodesic polar
coordinates $(r,\theta)$ about the center of $B_R$, the Laplacian is
\[
 \Delta u=\frac{1}{\sin r}\,\partial_r\bigl(\sin r\,\partial_r u\bigr)
          +\frac{1}{\sin^2 r}\,\partial_\theta^2 u .
\]
We expand $u(r,\cdot)$ in spherical harmonics on $\mathbb S^1$.
Each harmonic $Y$ of frequency $m$ satisfies $-Y''=m^2Y$.
Substituting $u(r,\theta)=f(r)Y(\theta)$ into the equation and using
$\nu=\partial_r$ on $\partial B_R$, we obtain
\[
 -(\sin r\,f')'+\frac{m^2}{\sin r}f=\lambda\sin r\,f
 \quad (0<r<R),\qquad f'(R)=\alpha f(R).
\]
For each $m\ge0$, let $\lambda_{m,k}(B_R,-\alpha)$, $k=1,2,\ldots$,
denote the eigenvalues of this Sturm-Liouville problem.
Thus $\lambda_{0,2}(B_R,-\alpha)$ is the second radial eigenvalue,
and $\lambda_{1,1}(B_R,-\alpha)$ is the lowest eigenvalue in angular
frequency one.

For $0<\alpha<\sigma_1(B_R)$, the following theorem identifies the sharp
threshold radius $R_\alpha$ up to which the spherical cap $B_R$ maximizes
the perimeter-normalized second Robin eigenvalue among simply connected
Lipschitz domains of the same area. Beyond this threshold, the second
Robin eigenspace of $B_R$ is purely radial, and we construct arbitrarily
small smooth area-preserving perturbations of $B_R$ that strictly increase
this eigenvalue, thereby answering the spherical part of Question~\ref{ques:laugesen-radial}.

\begin{theorem}\label{thm:s2-sharp intro}
For each \(0<\alpha<\sigma_1(B_R)\), there is a sharp threshold radius
$R_\alpha\in(\pi/2+\arctan\alpha,\pi)$ such that 
the eigenspace corresponding to $\lambda_2(B_R;-\alpha)$
is purely radial if and only if $R>R_\alpha$.
The following statements also hold.
\begin{enumerate}
\item\label{it:s2-interior intro}
The inequality
\begin{equation}
\label{thm1.6 intro eq}
    \lambda_2\!\left(\Omega;-\alpha\frac{P(B_R)}{P(\Omega)}\right)
 \le \lambda_2(B_R;-\alpha) 
\end{equation}
holds for every simply connected Lipschitz domain
\(\Omega\subset\mathbb S^2\) with \(|\Omega|=|B_R|\) if and only if
\(R\le R_\alpha\).   Moreover, equality in~\eqref{thm1.6 intro eq} holds if and only if
\(\Omega\) is a spherical cap.

\item
For  $R\in (R_\alpha,\pi)$, there exists a smooth family of simply
connected domains $\Omega_t\subset\mathbb S^2$ with $\Omega_0=B_R$ and
$|\Omega_t|=|B_R|$. For all sufficiently small $t\ne0$,
\[
 \lambda_2\!\left(\Omega_t;-\alpha\frac{P(B_R)}{P(\Omega_t)}\right)
 > \lambda_2(B_R;-\alpha).
\]
\end{enumerate}
\end{theorem}

\begin{remark}
For every $0<R<\pi$, the comparison in Theorem~\ref{thm:s2-sharp intro}
also holds at both endpoints. Provenzano and Savo \cite[Theorem~1.1]{PS26}
proved the Neumann case $\alpha=0$, including its equality characterization.
At the Steklov cases $\alpha=\sigma_1(B_R)$, the comparison is equivalent
to $\sigma_1(\Omega)P(\Omega)\le 2\pi$ and was proved by Langford and
Laugesen \cite[Section~5, (16)]{LL25}.
\end{remark}

\begin{corollary}\label{cor:s2-area intro}
Let $R_\alpha$ be the sharp threshold radius of Theorem~1.6 and let
\[
 R_{\max}=\min_{\alpha>0} R_\alpha .
\]
For $0<R<\pi$, the inequality
\[
 \lambda_2\!\left(\Omega;-\alpha\frac{P(B_R)}{P(\Omega)}\right)
 \le \lambda_2(B_R;-\alpha)
\]
holds for every simply connected Lipschitz domain $\Omega\subset\mathbb S^2$
of area $|B_R|$ and every $0\le\alpha\le1/\sin R$ if and only if
$R\le R_{\max}$.
\end{corollary}

The paper is organized as follows.
Section~2 establishes weighted boundary area estimates.
Section~\ref{sec:profiles} describes the second Robin eigenspace on model balls
and estimates the energy of the extended radial profile.
Section~\ref{sec:nonpositive} proves the comparison in Euclidean and hyperbolic
space, and Section~\ref{sec:spherical} proves the spherical comparison for $n\ge 3$.
Section~\ref{sec:sphere-two} determines the sharp threshold radius on $\mathbb{S}^2$
and constructs counterexamples beyond that radius.
Section~\ref{sec:robin-steklov-comparisons} derives further Robin and Steklov
eigenvalue comparisons.

\section{Perimeter comparisons for distance balls}\label{sec:perim}

Let $n\ge2$. For each $p\in M_K^n$, let \(B_r(p)\) denote the geodesic ball of radius \(r\) centered at \(p\).
In geodesic polar coordinates about $p$, we have
\[
 r(x) = d_g(p,x),\qquad \text{sn}_K(r)=
 \begin{cases}
 \frac{1}{\sqrt{K}}\sin (\sqrt{K}r )&  K>0,\\
 r & K=0,\\
 \frac{1}{\sqrt{-K}}\sinh (\sqrt{-K}r) &K<0.
 \end{cases} \qquad g= dr^2+\text{sn}_K(r)^2\,g_{\mathbb{S}^{n-1}}
\]
To prove Theorems~\ref{thm:main K<0} and~\ref{thm:spherical} for arbitrary $K$, we may rescale the
metric and the Robin parameter so that $K\in\{-1,0,1\}$. 

The isoperimetric inequality in space forms gives
\(P(B_R)\le P(\Omega)\) when \(|B_R|=|\Omega|\) (see \cite{Ros05}).

\begin{lemma}\label{lem:local-area}
Let $\Omega\subset M_K^n$ be a bounded Lipschitz domain. Suppose that  either \[ \text{ $K\leq 0$ and \(\Omega\) is outward minimizing, }  \]
or
\[
\text{$K>0$ and  $\Omega$ satisfies the hypothesis \eqref{outward minimizing in hemi-sphere}.}
\]
For each \(p\in M_K^n\), we have
\begin{equation}\label{eq:local-area}
 \mathcal H^{n-1}(\partial\Omega\cap B_r(p))
 \le \mathcal H^{n-1}(\partial B_r(p)\setminus\Omega)
\end{equation}
for almost every \(r>0\) in Euclidean or hyperbolic space, and for
almost every \(0<r<\pi/2\) on the sphere.
\end{lemma}
\begin{proof}
If \(K\leq 0\),  by subadditivity \cite[Section~4, property~(c)]{Amb02}, we have
\[
 P(\Omega\cap B_r(p))+P(\Omega\cup B_r(p))\le P(\Omega)+P(B_r(p))
\]
Since $\Omega$ is outward minimizing, $P( \Omega)\leq P(\Omega\cup B_r(p)). $ Thus, we have \(P(\Omega\cap B_r(p))\le P(B_r(p))\).

If $K\geq 0$, let \(\mathbb{S}^n_+\) be the open hemisphere in the hypothesis.
Exhaust \(\mathbb{S}^n_+\) by open concentric caps \(S_j\) with
\(\overline{S_j}\subset \mathbb{S}^n_+\) and radii increasing to \(\pi/2\).
For \(r<\pi/2\), let \(A_j=B_r(p)\cap S_j\),
then the difference \((\Omega\cup A_j)\setminus\Omega\) is contained in
\(\overline{S_j}\). Subadditivity and \eqref{outward minimizing in hemi-sphere}, it follows that
\[
 P(\Omega\cap A_j)\le P(A_j)\le P(B_r(p)).
\]
For the last inequality, it follows $A_j$ is convex, therefore satisfies the hypothesis \eqref{outward minimizing in hemi-sphere}. Since \(\Omega\subset \mathbb{S}^n_+\), the sets
\(\Omega\cap A_j\) converge in measure to \(\Omega\cap B_r(p)\).
Lower semicontinuity gives the desired perimeter bound on the sphere.

The slices \(\partial\Omega\cap\partial B_r(p)\) are pairwise
disjoint as \(r\) varies. Finiteness of \(P(\Omega)\) implies that
at most countably many have positive \(\mathcal H^{n-1}\)-measure.
At each remaining radius, the boundary of \(\Omega\cap B_r(p)\)
consists of
\(\partial\Omega\cap B_r(p)\) and \(\Omega\cap\partial B_r(p)\) up to a set of zero \(\mathcal H^{n-1}\)-measure.
 Subtracting
\(\mathcal H^{n-1}(\Omega\cap\partial B_r(p))\) from
\(P(\Omega\cap B_r(p))\le P(B_r(p))\) proves \eqref{eq:local-area}.
\end{proof}

\begin{lemma}\label{lem:radial-boundary}
Suppose  \(\Omega\) is a
bounded outward-minimizing Lipschitz domain in $M_K^n\ ( K\leq 0)$. Let \(G\in C^1([0,R])\) be
nondecreasing with \(G(R)=1\), and \(G(r)=1+d(r-R)\) for
\(r\ge R\), where \(d\ge0\). Then
\begin{equation}\label{eq:radial-boundary}
 \int_{\partial\Omega}(1-G(r))\,dS_g
 \le \int_{B_R(p)\setminus\Omega}\bigl(G'(r)-d\bigr)\,dV_g .
\end{equation}
\end{lemma}
\begin{proof}
For \(r<R\), write \(1-G(r)=\int_r^R G'(t)\,dt\). Since
\(G'\ge0\), Tonelli's theorem and \eqref{eq:local-area} give
\begin{align*}
 \int_{\partial\Omega\cap B_R(p)}(1-G(r))\,dS_g
 &=\int_0^R G'(t)\mathcal H^{n-1}(\partial\Omega\cap B_t(p))\,dt\\
 &\le\int_0^R G'(t)\mathcal H^{n-1}(\partial B_t(p)\setminus\Omega)\,dt
 =\int_{B_R(p)\setminus\Omega}G'(r)\,dV_g .
\end{align*}
The vector field $X=(r-R)_+\partial_r$ is locally Lipschitz and
vanishes near $p$. For $r>R$, we have
\( \text{div}X = 1+(n-1)\frac{\text{sn}_K'(r)}{\text{sn}_K(r)}(r-R)\ge1\). Thus the divergence theorem on \(\Omega\)
gives
\[
 \int_{\partial\Omega}(r-R)_+\,dS_g
 \ge \int_{\partial\Omega}\langle X,\nu\rangle_g\,dS_g
 =\int_\Omega\operatorname{div}X\,dV_g
 \ge |\Omega\setminus B_R(p)| .
\]
Since $1-G = -d (r-R)_+$ if $r>R,$ together with \(|\Omega\setminus B_R(p)|=|B_R(p)\setminus\Omega|\)
gives \eqref{eq:radial-boundary}.
\end{proof}

\section{The equal-volume ball and its radial profile}\label{sec:profiles}

In Sections~3--5, we consider radii $R>0$, restricting to $0<R<\pi/2$
on the unit sphere.
In each case $\text{sn}_K'(r)>0$ for $0\le r\le R$, and
\[
 \frac{d}{dr}\left(\frac{\text{sn}_K'(r)}{\text{sn}_K(r)}\right)
 =-\frac{1}{\text{sn}_K(r)^2}\qquad(0<r\le R).
\]

\begin{lemma}\label{lem:steklov-ball}
Let $B_R$ be a geodesic ball in $M_K^n$ with radius $R$. The first positive Steklov eigenvalue of $B_R$ is
\begin{equation}\label{eq:steklov-ball}
 \sigma_1(B_R)=
 \begin{cases}
  1/R, & K=0,\\[3pt]
  \displaystyle
  \frac{\sinh^{n-1} R}{\int_0^R\sinh^{n-1}t\,dt}-(n-1)\coth R,
       & K=-1,\\[8pt]
  \displaystyle
  \frac{\sin^{n-1} R}{\int_0^R\sin^{n-1}t\,dt}-(n-1)\cot R,
       &K=1 .
 \end{cases}
\end{equation}
In particular $R\sigma_1(B_R)=1+O(R^2)$ as $R\downarrow0$ on the sphere.
\end{lemma}

\begin{proof}
By Escobar \cite[Lemma~3]{Escobar},  $\sigma_1(B_R)=h'(R)/h(R)$, where $h$ is defined by
\[
 h(r)=\frac{\displaystyle\int_0^r \text{sn}_K(t)^{n-1}\,dt}
            {\text{sn}_K(r)^{n-1}} .
\]
Taking the logarithmic derivative at $R$ gives
\[
 \sigma_1(B_R)=\frac{\text{sn}_K(R)^{n-1}}
                 {\displaystyle\int_0^R\text{sn}_K(t)^{n-1}\,dt}
          -(n-1)\frac{\text{sn}_K'(R)}{\text{sn}_K(R)} .
\]
That
yields \eqref{eq:steklov-ball}. On the sphere, the Taylor expansion of
$\sin r$ gives $h(r)=r/n+O(r^3)$ and $h'(r)=1/n+O(r^2)$. Hence
$R\sigma_1(B_R)=1+O(R^2)$ as $R\downarrow0$.
\end{proof}

In the Euclidean and hyperbolic
space, for $\alpha\ge 0$, choose geodesic normal coordinates $x=(x_1,\ldots,x_n)$ centered
at $a$, and write $\theta_i=x_i/r$ for $r=|x|>0$. Each eigenfunction corresponding to
$\lambda_2(B_R;-\alpha)$ has the form
$g(r)\theta_i$, $1\le i\le n$. See Freitas and Laugesen \cite[Proposition~5]{FL21} for the
Euclidean case and Li, Wang, and Wu \cite[Proposition~3.1]{LWW22}
for the hyperbolic case.
\begin{lemma}\label{lem:ball-profile}
For $\alpha\ge0$, let $\lambda=\lambda_2(B_R;-\alpha)$.
Its eigenspace is spanned by $g(r)\theta_i$, $1\le i\le n$, where
$\theta_i = x_i/r$ and $g$ satisfies
\begin{equation}\label{eq:ball-ode}
 (\mathrm{sn}_K(r)^{n-1}g')'=\mathrm{sn}_K(r)^{n-1}
   \left(\frac{n-1}{\mathrm{sn}_K(r)^2}-\lambda\right)g,
 \qquad g(0)=0,\quad g(R)=1,\quad g'(R)=\alpha .
\end{equation}
The map $\alpha\mapsto\lambda_2(B_R;-\alpha)$ is strictly decreasing
and concave, and $\lambda_2(B_R;-\sigma_1(B_R))=0$. In particular,
\begin{equation}\label{eq:model-concave-parameter}
 \lambda_2(B_R;-\tau\sigma_1(B_R))
 \ge(1-\tau)\lambda_2(B_R;0)\qquad(0\le\tau\le1).
\end{equation}
On the sphere, $\lambda_2(B_R;0)\ge(n-1)/\sin^2 R$.
\end{lemma}
\begin{proof}
In Euclidean space, it follows
from Freitas and Laugesen \cite[Proposition~5]{FL21}. In hyperbolic space, it follows from Li, Wang, and Wu
\cite[Proposition~3.1]{LWW22}. We prove the corresponding assertion
on the unit sphere, where $0<R<\pi/2$.

Let $u$ be the positive first Dirichlet eigenfunction of $B_R$, with Dirichlet
eigenvalue $\lambda^D_1(B_R)$. Thus $u$ is radial and satisfies
\[
 u''+(n-1)\cot r\,u'+\lambda^D_1(B_R) u=0,\qquad u(R)=0.
\]
Differentiating the radial equation shows that $w=u'(r)\theta_1$
satisfies $-\Delta w=\lambda^D_1(B_R) w$ in $B_R$.
At $r=R$, we also have
\[
 \partial_\nu w=-(n-1)\cot R\,w.
\]
Since the first Robin eigenfunction is also radial, it is orthogonal to
$w$ (because $\theta_1$ has zero spherical mean). The variational
characterization of $\lambda_2$ therefore gives
\[
 \lambda_2(B_R;-\alpha)
 \le \lambda^D_1(B_R)-\bigl((n-1)\cot R+\alpha\bigr)
       \frac{\displaystyle\int_{\partial B_R}w^2\,dS_g}
            {\displaystyle\int_{B_R}w^2\,dV_g}
 <\lambda^D_1(B_R).
\]
The last inequality follows from $R<\pi/2$, $\alpha\ge0$.

We now exclude a radial eigenfunction of $\lambda_2(B_R;-\alpha)$.
Such an eigenfunction $\varphi=\varphi(r)$ would change sign by orthogonality to the
positive first Robin eigenfunction. If $r_0\in(0,R)$ were its first
zero, then $\varphi|_{B_{r_0}}$ would have a fixed sign and would
therefore be a first Dirichlet eigenfunction of $B_{r_0}$. Strict
Dirichlet domain monotonicity would then give
\[
 \lambda_2(B_R;-\alpha)
 =\lambda_1^D(B_{r_0})>\lambda_1^D(B_R),
\]
contrary to the preceding inequality.

For a fixed radial factor, a higher spherical harmonic degree gives
a larger Rayleigh quotient. It follows that the second eigenvalue
is the lowest eigenvalue in degree one. Its radial factor is simple
and may be chosen positive on $(0,R)$ by Sturm--Liouville theory.
The Robin condition and uniqueness for the radial equation at $R$
give $g(R)\ne0$. Since the degree-one spherical harmonics are spanned
by $\theta_1,\ldots,\theta_n$, this proves the claimed description of
the spherical eigenspace.

In all three space forms, separation of variables now gives
\eqref{eq:ball-ode}. Regularity at the center gives $g(0)=0$, and
the Robin condition gives $g'(R)=\alpha g(R)=\alpha$ under our
normalization. And $g$ has the expansion
$g(r)=cr+O(r^3)$ with $c>0$ as $r\downarrow0$.

$\lambda_2(B_R;-\alpha) $ is the infimum of affine
functions of $\alpha$. This gives concavity. Since we have $\lambda_2(B_R;-\sigma_1(B_R)) = 0$, concavity then yields \eqref{eq:model-concave-parameter}. 

Finally, on the unit sphere with $\alpha=0$, we have
$\sin r\le\sin R$ for $0<r<R<\pi/2$. Hence the Rayleigh quotient gives
\[
 \lambda_2(B_R;0)
 =\frac{\displaystyle\int_0^R
     \left(g'(r)^2+\frac{n-1}{\sin^2 r}\,g(r)^2\right)
     \sin^{n-1}r\,dr}
   {\displaystyle\int_0^R g(r)^2\sin^{n-1}r\,dr}
 \geq\frac{n-1}{\sin^2 R}. \qedhere
\]
\end{proof}

For the rest of this section and in Sections~4 and~5,
assume $0\le\alpha\le\sigma_1(B_R)$.
Thus $\lambda_2(B_R;-\alpha)\ge0$. We extend $g$ by its
tangent line at the boundary,
\begin{equation}\label{eq:affine-profile}
 g(r)=1+\alpha(r-R)\qquad(r\ge R).
\end{equation}

\begin{lemma}\label{lem:profile-concavity}
Let $B_R$ be a geodesic ball in $M_K^n$. Then the following statements hold.
\begin{enumerate}
\item[\textup{(1)}] $g'(r)>0$ for $0<r<R$.

\item[\textup{(2)}] If $\lambda_2(B_R;-\alpha)\ge (n-1)K$, then $g$ is nondecreasing
and concave on $[0,\infty)$. Moreover,
\begin{equation}\label{eq:profile-slopes}
 g'(r)\ge\alpha \quad (0<r<R),\qquad
 0\le r g'(r)\le g(r) \quad (r>0).
\end{equation}
\end{enumerate}
\end{lemma}

\begin{proof}
In \eqref{eq:ball-ode} the factor $(n-1)/\text{sn}_K(r)^2-\lambda_2(B_R;-\alpha)$ strictly
decreases from $+\infty$. Thus $\text{sn}_K(r)^{n-1}g'$ increases
from zero and, if the factor changes sign, subsequently decreases.
Its endpoint value $\text{sn}_K(R)^{n-1}\alpha$ is nonnegative, thus $g'(r)>0$ for $0<r<R$.

Comparison of the equations for $g$ and $\text{sn}_K$ gives the identity
\begin{equation}
    \big[\text{sn}_K(r)^{n-1}(\text{sn}_K(r)g'-\text{sn}_K'(r)g)\big]'
 =\text{sn}_K(r)^{n-1}g\,(-n \text{sn}_K''(r)-\lambda_2(B_R;-\alpha)\text{sn}_K(r)).
 \label{lemma3.3 eq1}
\end{equation}
Its right-hand side is nonpositive in Euclidean
space, in hyperbolic space, and on the sphere when $\lambda_2(B_R;-\alpha)\ge n$. Integration gives
$$g'-\frac{\text{sn}_K'(r)}{\text{sn}_K(r)}g\le0$$ in these cases. Differentiating \eqref{eq:ball-ode} gives
\[
 \frac{(\text{sn}_K(r)^{n-1}g'')'}{\text{sn}_K(r)^{n-1}}
 =\frac{2(n-1)}{\text{sn}_K(r)^2}(g'-\frac{\text{sn}_K'(r)}{\text{sn}_K(r)}g)-\lambda_2(B_R;-\alpha) g'\le0 .
\]
Since $\text{sn}_K(r)^{n-1}g''\to0$ at the pole, $g''\le0$ follows. In the
remaining spherical range $n-1\le\lambda_2(B_R;-\alpha)<n$, the identity \eqref{lemma3.3 eq1}
gives $g'-\frac{\text{sn}_K'(r)}{\text{sn}_K(r)}g\ge0$, and the equation \eqref{eq:ball-ode} gives
\[
 g''=(n-1-\lambda_2(B_R;-\alpha))g-(n-1)\cot r\,(g'-g\cot r)\le0 .
\]
The affine extension matches the endpoint slope. Concavity and
$g(0)=0$ now imply \eqref{eq:profile-slopes}.
\end{proof}

Let
\begin{equation}\label{eq:energy-density}
 F(r)=g'(r)^2+\left(\frac{n-1}{\text{sn}_K(r)^2}-\lambda_2(B_R;-\alpha)\right)g(r)^2 .
\end{equation}
Multiplication of \eqref{eq:ball-ode} by $g$ gives
$(\text{sn}_K(r)^{n-1}gg')'=\text{sn}_K(r)^{n-1}F$ in $B_R$. Then integration in polar coordinates yields
\begin{equation}\label{eq:energy-ball}
 \int_{B_R}F\,dV_g=\alpha P(B_R).
\end{equation}

\begin{lemma}\label{lem:radial-energy}
Under the same assumptions as in Lemma~\ref{lem:profile-concavity} (2), we have
\begin{align}
 F(r)-F(R)&\ge2\alpha\big(g'(r)-\alpha\big)
                       &&(0<r<R),\label{eq:interior-energy}\\
 F(r)&\le F(R)        &&(r>R).\label{eq:exterior-energy}
\end{align}
 On the sphere, \eqref{eq:exterior-energy} holds for $R<r\le\pi/2$.
Equality in either inequality holds if and only if \( M_K^n=\mathbb{R}^n\) and \(\alpha=1/R\).
\end{lemma}
\begin{proof}
Let
\[
 A(r)=\left(\frac{n-1}{\text{sn}_K(r)^2}-\lambda_2(B_R;-\alpha)\right)g(r)^2,
 \qquad F(r)=g'(r)^2+A(r).
\]
Since $g'(R)=\alpha$, for $0<r<R$ we have
\[
 F(r)-F(R)-2\alpha\bigl(g'(r)-\alpha\bigr)
 =\bigl(g'(r)-\alpha\bigr)^2+A(r)-A(R).
\]
For $r>R$, we have $g'(r)=\alpha$, so
$F(r)-F(R)=A(r)-A(R)$. Thus both inequalities follow once we show
that $A$ is nonincreasing.

Recall from \eqref{eq:profile-slopes} that $g$ is nondecreasing
and $g(r)/r$ is nonincreasing. In Euclidean space,
\[
 A(r)=(n-1)\left(\frac{g(r)}r\right)^2-\lambda_2(B_R.-\alpha) g(r)^2.
\]
Both terms are nonincreasing. Equality holds would force  $g'=\alpha.$ By  Freitas and Laugesen \cite[Proposition~5]{FL21}, it follows $\lambda_2(B_R;-\alpha)=0.$
Then $\alpha=1/R$ by
Lemma~\ref{lem:ball-profile} and \eqref{eq:steklov-ball}.
In this case $g(r)=r/R$, so $F\equiv n/R^2$ and both
inequalities are equalities.

In hyperbolic space, $g/\sinh{r} = (g/r) (r/\sinh{r})$ is strictly decreasing. Hence
\[
 A(r)=(n-1)\left(\frac{g(r)}{\sinh r}\right)^2-\lambda_2(B_R;-\alpha) g(r)^2
\]
is strictly decreasing.

On the sphere, we have
\[
 A(r)=(n-1-\lambda_2(B_R;-\alpha))g(r)^2+(n-1)\bigl(g(r)\cot r\bigr)^2.
\]
The first term is nonincreasing because $\lambda_2(B_R;-\alpha)\ge n-1$.
For $0<r\le\pi/2$, $g(r)\cot r=(g(r)/r)(r\cot r)$ is also nonnegative
and strictly decreasing. This proves strict decrease of $A$ and completes the proof.
\end{proof}

\section{The Euclidean and hyperbolic comparisons}\label{sec:nonpositive}

We first record a variational observation common to all three
space forms. Fix \(\alpha\in [0,\sigma_1(B_R)]\) and let \(\gamma=\alpha P(B_R)/P(\Omega)\).
By Lemma~\ref{lem:ball-profile}, \(\lambda_2(B_R;-\alpha)\ge0\). Define a finite
positive measure on \(\overline\Omega\) by
\begin{equation}\label{eq:mixed-measure}
 d\eta=\lambda_2(B_R;-\alpha)\,dV_g|_\Omega+\gamma\,dS_g|_{\partial\Omega},
 \qquad \eta(\overline{\Omega})=\lambda_2(B_R;-\alpha)|\Omega|+\alpha P(B_R)>0 .
\end{equation}
For \(u,v\in H^1(\Omega)\), set
\begin{equation}\label{eq:mixed-form}
 Q(u,v)=\int_\Omega\langle\nabla u,\nabla v\rangle_g\,dV_g
        -\lambda_2(B_R;-\alpha)\int_\Omega uv\,dV_g-\gamma\int_{\partial\Omega}uv\,dS_g,
 \qquad Q(v)=Q(v,v).
\end{equation}

\begin{lemma}\label{lem:centered-test}
If \(v\in H^1(\Omega)\) is nonzero,
\(\int_{\overline\Omega}v\,d\eta=0\), and \(Q(v)\le0\), then
\(\lambda_2(\Omega;-\gamma)\le\lambda_2(B_R;-\alpha)\). If \(Q(v)<0\), the eigenvalue
inequality is strict.
\end{lemma}
\begin{proof}
We have \(Q(1)=-\eta(\overline{\Omega})<0\) and
\(Q(1,v)=-\int_{\overline\Omega}v\,d\eta=0\).
By bilinearity, $Q$ is non-positive in the subspace $\text{span}\{1,v\}.$
Hence the min--max principle \eqref{eq:minmax} gives
$\lambda_2(\Omega;-\gamma)\le\lambda_2(B_R;-\alpha)$.
If $Q(v)<0$, then $Q$ is negative definite on $\text{span}\{1,v\}$, thus $\lambda_2(\Omega;-\gamma)<\lambda_2(B_R;-\alpha)$.
\end{proof} Thus, it suffices to find a nonzero \(v\in H^1(\Omega)\) such that \(\int_{\overline{\Omega}} v\,d\eta=0\) and \(Q(v)\le 0\).
\subsection{The center of mass}
Now let \(\Omega\) be
outward minimizing in $M_K^n\ (K\leq 0)$. The affine extension \eqref{eq:affine-profile}
satisfies $\int_0^\infty g(t)\,dt=+\infty$. By the argument of Freitas
and Laugesen \cite[Proposition~2]{FL21}, the following function attains
its minimum at some $p\in M_K^n$.
\[
 L: y\longmapsto \int_{\overline\Omega}\Phi(d(y,x))\,d\eta(x),
 \qquad \Phi(r)=\int_0^r g(t)\,dt .
\]
We choose the center at $p.$

For \(x\ne p\), let \(\theta_p(x)\in T_pM_K^n\)
be the initial unit tangent vector of the geodesic from \(p\) to \(x\).
By the first variation formula,
\[
 \left.\nabla_y\Phi(d(y,x))\right|_{y=p}=-g(r)\theta_p(x).
\]
At \(x=p\) the gradient is zero since \(g(0)=0\). Since \(\nabla L(p)=0\),
we obtain
\begin{equation}\label{eq:nonpos-center}
 \int_{\overline\Omega} g(d(p,x))\,\theta_p(x)\,d\eta(x)=0,
\end{equation}
where the integrand is defined to be zero at \(x=p\).

In geodesic normal coordinates centered at \(p\), let
\(\theta_p(x)=\theta_i=x_i/r\). We conclude that the trial functions
\(v_i(x)=g(r)\theta_i \in H^1(\Omega)\), with \(v_i(p)=0\), satisfy
\begin{equation}
    \int_{\overline\Omega}v_i\,d\eta=0,\qquad i=1,\ldots,n.
 \label{zero-mean}
\end{equation}
\subsection{Comparison on the centered ball}
Since 
\(|B_R(p)\setminus\Omega|=|\Omega\setminus B_R(p)|\),
Lemma~\ref{lem:radial-energy} implies
\begin{align}
 \int_{B_R(p)} F\,dV_g-\int_\Omega F\,dV_g
&=\int_{B_R(p)\setminus\Omega}(F(r)-F(R))\,dV_g
   +\int_{\Omega\setminus B_R(p)}(F(R)-F(r))\,dV_g \notag\\
 &\ge 2\alpha\int_{B_R(p)\setminus\Omega}(g'(r)-\alpha)\,dV_g .
 \label{eq:np-deficit}
\end{align}
For \(\alpha=0\) the interior estimate is strict on \(0<r<R\), so
\eqref{eq:np-deficit} is strict if \(|B_R(p)\setminus\Omega|>0\).
Apply Lemma~\ref{lem:radial-boundary} with \(G=g\) and \(d=\alpha\).
We obtain
\[
 \int_{\partial\Omega}(1-g^2)\,dS_g
 +\int_{\partial\Omega}(1-g)^2\,dS_g = 2 \int_{\partial\Omega}(1-g)dS_g\le 2\int_{B_R(p)\setminus\Omega}(g'-\alpha)\,dV_g
       .
\]
The identity \eqref{eq:energy-ball} says
\(\int_{B_R(p)} F\,dV_g=\alpha P(B_R(p))=\gamma P(\Omega)\). Hence
\begin{align}
 \gamma \int_{\partial\Omega}g^2\,dS_g-\int_\Omega F\,dV_g
 &\ge 2(\alpha-\gamma )\int_{B_R(p)\setminus\Omega}(g'-\alpha)\,dV_g
     +\gamma \int_{\partial\Omega}(1-g)^2\,dS_g \ge 0 .
 \label{eq:np-summed}
\end{align}
Indeed \(0\le \gamma \le\alpha\) by isoperimetry and
\(g'\ge\alpha\) in the ball by Lemma~\ref{lem:profile-concavity}.

The identities $\sum_i\theta_i^2=1$ and
$\sum_i|\nabla_{\mathbb S^{n-1}}\theta_i|^2=n-1$ give, 
away from $p$,
\[
 \sum_{i=1}^n v_i^2=g^2,
 \qquad
 \sum_{i=1}^n|\nabla v_i|_g^2=g'^2+\frac{n-1}{\text{sn}_K(r)^2}g^2 .
\]
By \eqref{zero-mean}, $\int_{\overline\Omega}v_i\,d\eta=0$ and \[
\sum_iQ(v_i)=\int_\Omega F\,dV_g-\gamma \int_{\partial\Omega}g^2\,dS_g\le0. \]
Thus $Q(v_i)\le0$ for some $i$. Each $v_i$ is nonzero on an open subset of $\Omega$, so Lemma~\ref{lem:centered-test} gives \eqref{eq:main}.
\subsection{Equality and the Euclidean normalization}
If equality holds when \(\alpha=0\), strictness in
\eqref{eq:np-deficit} forces \(|B_R(p)\setminus\Omega|=0\), whence
\(|B_R(p)\mathbin\triangle\Omega|=0\). Thus $B_R(p)=\Omega.$

If equality holds when \(\alpha>0\), then \(\gamma >0\) and
\eqref{eq:np-summed} forces
\(\int_{\partial\Omega}(1-g)^2\,dS_g=0\). It implies \(g(r)=1\) on \(\partial\Omega\).
Recall that $g$ is strictly increasing on \((0,R)\) and has strictly
increasing outside, so \(\partial\Omega\subset\partial B_R(p)\).
Both \(B_R(p)\) and \(M_K^n\setminus\overline B_R(p)\) is connected, and
\(\Omega\) is relatively open and relatively closed in each.
Boundedness excludes \(M_K^n\setminus\overline B_R(p)\), and nonemptiness
forces \(B_R(p)\subset\Omega\). Openness now gives \(\Omega=B_R(p)\).
Conversely a ball has the same perimeter and spectrum as \(B_R(p)\)
and attains equality in \eqref{eq:main}.

\section{The spherical comparison in Higher dimensions}\label{sec:spherical}
Throughout this section, we assume $n\geq 3$, while the case $n = 2$ will be treated in the next section.

 To establish the spherical case of Theorem~\ref{thm:spherical}, we will prove that
\begin{theorem}
    There is a number $\rho_n\in(0,\pi/2)$
such that, for every $0<R<\rho_n$ and every $\alpha\in [0,\sigma_1(B_R)]\ $,
\begin{equation}\label{eq:sphere-conclusion}
 \lambda_2\!\left(\Omega;-\alpha\frac{P(B_R)}{P(\Omega)}\right)
 \leq \lambda_2(B_R;-\alpha)
\end{equation}
whenever $\Omega\subset\mathbb S^n$ is a connected Lipschitz domain of volume $|B_R|$ and 
satisfying the condition \eqref{outward minimizing in hemi-sphere}. Equality  in \eqref{eq:sphere-conclusion} holds if and only if
$\Omega$ is a geodesic ball.

\end{theorem}

It therefore suffices
to prove that \eqref{eq:sphere-conclusion} is strict whenever
\(\Omega\) is not a geodesic ball.

Suppose, to the contrary, that no such \(\rho_n\) exists. Then there
are radii \(R_j\downarrow0\), domains \(\Omega_j\) satisfying the
above hypotheses with \(|\Omega_j|=|B_{R_j}|\), and parameters
\(\alpha_j\in[0,\sigma_1(B_{R_j})]\) such that \(\Omega_j\) is not a
geodesic ball and
\[
 \lambda_2\!\left(\Omega_j;-\alpha_j
       \frac{P(B_{R_j})}{P(\Omega_j)}\right)
 \geq \lambda_2(B_{R_j};-\alpha_j).
\]
We suppress the index \(j\) in what follows. We continue to use the notation of the previous section, recall that
\[
 \gamma =\alpha\frac{P(B_R)}{P(\Omega)},
\]
and let \(\eta\) and \(Q\) be as in \eqref{eq:mixed-measure}
and \eqref{eq:mixed-form}. By Lemma~\ref{lem:centered-test},
the assumption \(\lambda_2(\Omega;-\gamma )\geq\lambda_2(B_R;-\alpha)\) implies that
\begin{equation}\label{eq:sphere-nonnegative}
 Q(u)\geq0
 \qquad\text{for every }u\in H^1(\Omega)
 \text{ such that }\int_{\overline\Omega}u\,d\eta=0.
\end{equation}
We first use \eqref{eq:sphere-nonnegative} to obtain a concentration
estimate for the probability measure
\(d\mu=d\eta/\eta(\overline\Omega)\).
\subsection{Concentration of the mixed measure}
\begin{lemma}\label{lemma:sphere-mass}
 There is a  positive dimensional constant $c_n$ such that $$\eta(\overline\Omega)=\lambda_2(B_R;-\alpha)|B_R|+\alpha P(B_R)
 \ \ge c_n |B_R|/R^2.$$
\end{lemma}

\begin{proof}
    If $\alpha\geq \frac{1}{2}\sigma_1(B_R)$, then we have 
    $
    \eta(\overline{\Omega})\geq \alpha P(B_R) \geq \frac{1}{2} \sigma_1(B_R) P(B_R)
    $. By Lemma~\ref{lem:steklov-ball}, $R\sigma_1(B_R)\to 1$, as $R\downarrow 0.$ And polar coordinates give $RP(B_R)/|B_R|\to n$ as $R\downarrow 0$. Thus there exist a constant $c_n$ such that \[
    \eta(\overline{\Omega}) \geq c_n\frac{|B_R|}{R^2}.
    \]

    Otherwise, by Lemma~\ref{lem:ball-profile}, concavity gives $\lambda_2(B_R;-\alpha)\ge\lambda_2(B_R;0)/2$.
In particular, on the sphere, $\lambda_2(B_R;0)\ge(n-1)/\sin^2 R$. This proves Lemma~\ref{lemma:sphere-mass}.

\end{proof}

To contradict \eqref{eq:sphere-nonnegative}, it suffices to construct functions whose energies $Q$ have negative sum.

\begin{lemma}\label{lem:sphere-concentration}
There is a point $z\in\mathbb S^n$ such that
\begin{equation}\label{eq:sphere-concentration}
 \int_{\overline{\Omega}} d(x,z)^2\,d\mu(x)\le C_n R^2 .
\end{equation}
If $0\le\lambda_2(B_R;-\alpha)<n-1$, then $R\alpha=1+O(R^2)$ and $R\gamma \ge c_n>0$
for all sufficiently small $R$.
\end{lemma}
\begin{proof}
In this lemma, we work with $\mathbb{S}^n \subset \mathbb{R}^{n+1}$, where $d(\cdot,\cdot)$ denotes the geodesic distance on $\mathbb{S}^n$ and $|\cdot|$
denotes the Euclidean norm.
Let $\bar x=\int_{\overline{\Omega}} x\,d\mu$ in $\mathbb R^{n+1}$. Since each component of $x-\bar{x}$ satisfies the hypotheses of \eqref{eq:sphere-nonnegative}, applying \eqref{eq:sphere-nonnegative} to each of these functions and summing the resulting
inequalities, we obtain
\[
 1-|\bar x|^2=\int_{\overline{\Omega}} |x-\bar x|^2\,d\mu
 \le \frac{n|B_R|}{\eta(\overline\Omega)}\le C_n R^2.
\]
Thus $z=\bar x/|\bar x|$ is defined for small $R$. Since
$\int |x-z|^2\,d\mu=2(1-|\bar x|)$ and
$d(x,z)\le(\pi/2)|x-z|$, proving \eqref{eq:sphere-concentration}.

Suppose $\lambda_2(B_R;-\alpha)<n-1$. The concavity and Neumann bound in
Lemma~\ref{lem:ball-profile} give
\[
 0\le 1-\frac{\alpha}{\sigma_1(B_R)}
 \le\frac{\lambda_2(B_R;-\alpha)}{\lambda_2(B_R;0)}\le\sin^2 R .
\]
Since $R\sigma_1(B_R)=1+O(R^2)$, this yields the stated estimate
for $R\alpha$. Hence $$\frac{\lambda_2(B_R;-\alpha)|B_R|}{(\alpha P(B_R))}=O(R^2) $$\text{and}
$$\mu(\partial\Omega)
=\frac{\alpha P(B_R)}{\lambda_2(B_R;-\alpha)|B_R|+\alpha P(B_R)}
\ge1/2$$ for small $R$.

By \eqref{eq:sphere-concentration}, choose $D\ge 2\sqrt{C_n},$  we have \begin{equation}
\label{outofball}
    \mu\bigl(\mathbb S^n\setminus B_{DR}(z)\bigr)
\leq\frac{1}{D^2R^2}\int_{\overline{\Omega}}d(x,z)^2\,d\mu
\leq\frac{C_n}{D^2}\le \frac{1}{4}. 
\end{equation}
On the boundary, 
$d\mu=\frac{\gamma }{\eta(\overline{\Omega})} dS_g|_{\partial\Omega}, 
$ so at least half
of $\partial\Omega$ lies in $B_{DR}(z)$. Applying Lemma~\ref{lem:local-area}
at a radius $t\in(DR,2DR)$ where it holds yields
\[
 \tfrac12P(\Omega)\le\mathcal H^{n-1}(\partial\Omega\cap B_t(z))
 \le P(B_t)\le C_n'P(B_R).
\]
Here $2DR<\pi/2$ for small $R$, and the last estimate follows from
$P(B_t)=|\mathbb S^{n-1}|\sin^{n-1}t$.  Thus \[
R\gamma =(R\alpha)\frac{P(B_R)}{P(\Omega)}\geq c_n>0.
\]
\end{proof}
\subsection{Centered trial functions}
Let $g$ be the function of Lemma~\ref{lem:ball-profile}, extended beyond
$R$ by \eqref{eq:affine-profile}. Compactness of the sphere ensures that
the Lyapunov function below attains a minimum. We truncate the extended
function at $3R$ by setting
\[
 G(r)=g(\min\{r,3R\}),\qquad h=G(3R)=1+2R\alpha .
\]
Thus $1\le h\le3+O(R^2)$, since $\alpha\le\sigma_1(B_R)$.
Fix $0<\delta<\pi/12$ and take $R$ small enough that $3R<\delta$.
The next lemma retains the ball profile near the center and bounds the
cost of extending the tests across the antipode.

\begin{lemma}\label{lem:sphere-tests}
There are $p\in\mathbb S^n$ and 
$u_1,\ldots,u_{n+1}\in H^1(\mathbb{S}^n)$  with $\int u_i\,d\mu=0$ such that
$\sum_i u_i^2\ge G(r)^2$, where $r=d(p,x)$. Their Dirichlet energy density
$E=\sum_i|\nabla u_i|^2$ satisfies, almost everywhere,
\[
 E=G'^2+\frac{n-1}{\sin^2 r}G^2\quad(0<r<\delta),
 \qquad E=O(1)\quad(r\ge\delta).
\]
\end{lemma}
\begin{proof}
Choose smooth monotone functions $0\le\xi,\zeta\le1$ on $[0,\pi]$, satisfying \[
\xi(r)=
\begin{cases}
1, & 0\leq r\leq 2\delta,\\
0, & 3\delta\leq r\leq\pi,
\end{cases}
\qquad
\zeta(r)=
\begin{cases}
0, & 0\leq r\leq\delta,\\
1, & 2\delta\leq r\leq\pi.
\end{cases}
\]
Let $\Phi(r)=\int_0^r\xi(t)G(t)\,dt$. Compactness gives a minimizer
$p$ of $\int_{\overline{\Omega}}\Phi(d(p,x))\,d\mu(x)$. At $p$ the first variation gives
\[
 \int_{\overline{\Omega}} \xi(r)G(r)\theta_p(x)\,d\mu(x)=0,
\]
where $\theta_p(x)$ is the initial unit tangent from $p$ to $x$.

Let $z$ be as in \eqref{eq:sphere-concentration}. Since $0\le\xi G\le h$
and $\xi G=h$ on $[3R,\delta]$, we have
$h(\min\{s,\delta\}-3R)\le\Phi(s)\le hs$ for $0\le s\le\pi$.
Minimality of $p$, Cauchy--Schwarz, and \eqref{eq:sphere-concentration}
therefore give
\[
 \int_{\overline\Omega}\min\{d(p,x),\delta\}\,d\mu(x)
 \le 3R+\int_{\overline\Omega}d(z,x)\,d\mu(x)\le C_n R.
\]
Integrating $\min\{d(p,z),\delta\}\le\min\{d(p,x),\delta\}+d(z,x)$
and taking $R$ sufficiently small gives $d(p,z)\le C_nR$.
The triangle inequality and \eqref{eq:sphere-concentration} now yield
$\int_{\overline\Omega}d(p,x)^2\,d\mu(x)\le C_nR^2$. In particular,
\[
 \int_{\overline\Omega}\zeta(r)\,d\mu
 \le \mu\{x:d(p,x)\ge\delta\}\le C_n R^2/\delta^2\le\tfrac12
\]
for sufficiently small $R$. In an orthonormal basis of $T_p\mathbb S^n$,
take
\[
 u_i=\xi(r)G(r)\theta_i\quad(1\le i\le n),\qquad
 u_{n+1}=2h\bigl(\zeta(r)-\int_{\overline{\Omega}}\zeta(r)\,d\mu\bigr).
\]
All these functions satisfy the condition in \eqref{eq:sphere-nonnegative}. For $r\le2\delta$, $\sum_{i=1}^nu_i^2=G^2$. For $r\ge2\delta$,  $u_{n+1} = 2h(1-\int_{\overline{\Omega}}\zeta(r)\,d\mu)\ge h=G$.  Thus, $\sum_{i=1}^{n+1}u_i^2 \ge G^2.$

For $r<\delta$, $\xi=1,\zeta=0$.
For $r\ge\delta$ all functions and their derivatives are bounded
uniformly.
\end{proof}

\subsection{Comparison of the energies}
 Recall that, in \eqref{eq:energy-ball}, we have proved 
\[
 F=g'^2+\left(\frac{n-1}{\sin^2r}-\lambda_2(B_R;-\alpha)\right)g^2,
 \qquad \int_{B_R} F\,dV_g=\alpha P(B_R)=\gamma P(\Omega)
\]
 In $B_R$, since $g$ is nondecreasing
and $g(R)=1$, similar to the proof of Lemma~\ref{lem:radial-boundary}, we have 
\begin{align*}
 \int_{\partial\Omega\cap B_R}(1-g^2)\,dS_g
 &=\int_0^R (g^2)'(t)\,\mathcal H^{n-1}(\partial\Omega\cap B_t(p))\,dt\\
 &\le\int_{B_R\setminus\Omega}(g^2)'(r)\,dV_g .
\end{align*}
Outside $B_R$, let $f=(G^2-1)\xi$, with the same cutoff as above.
The field $f\partial_r$, extended by zero in $B_R$, is Lipschitz and
vanishes near $-p$. Since $0\le f\le G^2-1$, the divergence theorem gives
\[
 \int_{\partial\Omega\setminus B_R}(G^2-1)\,dS_g
 \ge\int_{\Omega\setminus B_R}\bigl(f'+(n-1)\cot r\,f\bigr)\,dV_g .
\]
By Lemma~\ref{lem:sphere-tests}, $\sum_i u_i^2\ge G^2$ on $\overline\Omega$.
Since $\lambda_2(B_R;-\alpha),\gamma \ge0$ and $E=\sum_i|\nabla u_i|^2$, summing each $Q (u_i)$ gives
\[
 \sum_i Q(u_i)
 \le \int_\Omega (E-\lambda_2(B_R;-\alpha) G^2)\,dV_g
     -\gamma \int_{\partial\Omega}G^2\,dS_g .
\]
Subtracting the identity $\int_{B_R} F\,dV_g-\gamma P(\Omega)=0$, we obtain
\[
 \sum_i Q(u_i)
 \le \int_\Omega(E-\lambda_2(B_R;-\alpha) G^2)\,dV_g-\int_{B_R} F\,dV_g
     +\gamma \int_{\partial\Omega}(1-G^2)\,dS_g .
\]
In $B_R$ we have $G=g$ and $E-\lambda_2(B_R;-\alpha) G^2=F$. Thus the volume integrals
cancel on $B_R\cap\Omega$.
For the boundary term, the two preceding estimates give
\begin{align*}
 \gamma \int_{\partial\Omega}(1-G^2)\,dS_g
 &= \gamma \int_{\partial\Omega\cap B_R}(1-g^2)\,dS_g
    -\gamma \int_{\partial\Omega\setminus B_R}(G^2-1)\,dS_g\\
 &\le \int_{B_R\setminus\Omega}2\gamma gg'\,dV_g
    -\gamma \int_{\Omega\setminus B_R}\bigl(f'+(n-1)\cot r\,f\bigr)\,dV_g .
\end{align*}
Collecting all the
terms yields
\begin{equation}\label{eq:sphere-deficit}
 \sum_i Q(u_i)\leq
 -\int_{B_R\setminus\Omega}J\,dV_g+\int_{\Omega\setminus B_R}H\,dV_g ,
\end{equation}
where
\[
 J=F-2\gamma gg',\qquad H=E-\lambda_2(B_R;-\alpha) G^2-\gamma \bigl(f'+(n-1)\cot r\,f\bigr).
\]
Since $|B_R\setminus\Omega|=|\Omega\setminus B_R|$, it suffices to show that
$J>C$ in $B_R$ and $H\le C$ outside $B_R$, almost everywhere, for
\[
 C=J(R)=\alpha^2+\frac{n-1}{\sin^2R}-\lambda_2(B_R;-\alpha)-2\gamma \alpha.
\]

\begin{lemma}\label{lem:sphere-near}
For all sufficiently small $R$, $J(r)>C$ on $0<r<R$ and
$J(r)\le C$ on $R\le r\le3R$, where $J$ uses the affine extension
of $g$ beyond $R$.
\end{lemma}
\begin{proof}
If $\lambda_2(B_R;-\alpha)\ge n-1$, Lemmas~\ref{lem:profile-concavity}
and~\ref{lem:radial-energy} give $g'\ge\alpha$ and
$F(r)-F(R)>2\alpha(g'-\alpha)$ in the ball. Since $g\le1$ there,
\[
 J(r)-C\ge F(r)-F(R)-2\gamma (g'-\alpha)
 >2(\alpha-\gamma )(g'-\alpha)\ge0 .
\]
On $[R,3R]$, $F\le F(R)$, $g\ge1$ and $g'=\alpha$, so $J\le C$.

Suppose $0\le\lambda_2(B_R;-\alpha)<n-1$. We show that $J$ is strictly decreasing
on both sides of $R$. For $0\le r\le R$ write
$g(r)=\sin r\,v(r)/(\sin R\,v(R))$. The radial equation gives
\[
 (\sin^{n+1}r\,v')'=(n-\lambda_2(B_R;-\alpha))\sin^{n+1}r\,v,
 \qquad v(0)=1,\quad v'(0)=0.
\]
Integration gives $|v'(r)|\le nr\sup_{[0,r]}|v|$. A second integration
bounds this supremum by $(1-nr^2/2)^{-1}$, so $v=1+O(r^2)$ and
$v'=O(r)$. The equation then gives $v''=O(1)$.
Differentiating the representation for $g$ yields, uniformly in the ball,
\[
 g'=R^{-1}+O(R),\qquad g''=O(1),\qquad
 \frac{g}{\sin r}=O(R^{-1}),\qquad
 \left(\frac{g}{\sin r}\right)'=O(1).
\]
On $(R,3R)$ these estimates follow from
$g=\alpha r+(1-R\alpha)$, where $R\alpha=1+O(R^2)$ by
Lemma~\ref{lem:sphere-concentration}. For the last estimate use
$(r/\sin r)'=O(r)$ and $(1/\sin r)'=O(r^{-2})$.
Since $g=O(1)$ and $\lambda_2(B_R;-\alpha)<n-1$, differentiating
$F=g'^2+(n-1)(g/\sin r)^2-\lambda_2(B_R;-\alpha) g^2$ now gives
\[
 F'=O(R^{-1}),\qquad (gg')'=R^{-2}+O(1).
\]
By Lemma~\ref{lem:sphere-concentration}, $c_n/R\le \gamma \le\alpha=O(R^{-1})$.
Hence $J'=-2\gamma /R^2+O(R^{-1})<0$ on each interval. The affine extension
matches both $g$ and $g'$ at $R$, so $J$ is continuous there.
\end{proof}

\begin{proof}[Completion of the spherical comparison]
The lemma gives the required interior bound. On $R<r<3R$, $G=g$,
$\xi=1$ and $f'=2gg'$. Thus
$H=J-\gamma (n-1)\cot r\,(g^2-1)\le J\le C$.

For the remaining radii, observe that
\begin{equation}\label{eq:sphere-margin}
 C+\lambda_2(B_R;-\alpha)\ge\frac{n-1}{\sin^2R}-\alpha^2
 \ge\frac{n-2-o(1)}{R^2},
\end{equation}
by $\gamma \le\alpha$ and $R\alpha\le1+O(R^2)$. On $3R<r<\delta$, $G$
is constant. The exterior density is $H(r)=p(\cot r)$, where
\[
 p(y)=h^2\bigl((n-1)(1+y^2)-\lambda_2(B_R;-\alpha)\bigr)
                -\gamma (n-1)(h^2-1)y .
\]
By convexity it suffices to bound $p$ at $0$ and $\cot(3R)$. At zero,
$p(0)+\lambda_2(B_R;-\alpha)\le(n-1)h^2=O(1)$, so \eqref{eq:sphere-margin} applies.
At the other endpoint, compare the constant profile with the affine one
at $3R$. Since $h-1=2R\alpha$,
\[
 p(\cot(3R))-J(3R)
 =-\alpha^2+\gamma \alpha\bigl[2h-2(n-1)R\cot(3R)(h+1)\bigr].
\]
Here $2(n-1)R\cot(3R)\ge4/3-o(1)$ because $n\ge3$. As
$1\le h\le3+O(R^2)$, the bracket is at most
$(2/3)h-4/3+o(1)\le2/3+o(1)<1$. Hence
$p(\cot(3R))\le J(3R)\le C$ by $\gamma \le\alpha$ and
Lemma~\ref{lem:sphere-near}. This proves the bound on the constant interval.
For $r\ge\delta$, both $E$ and $\operatorname{div}(f\partial_r)$ are
uniformly bounded. Since $G=h\ge1$ and $\gamma =O(R^{-1})$, we have
$H+\lambda_2(B_R;-\alpha)\le O(R^{-1})\le C+\lambda_2(B_R;-\alpha)$ by \eqref{eq:sphere-margin}.

If $|B_R\setminus\Omega|>0$, \eqref{eq:sphere-deficit} and
$|B_R\setminus\Omega|=|\Omega\setminus B_R|$ now give $\sum_iQ(u_i)<0$,
contradicting \eqref{eq:sphere-nonnegative}. Otherwise, $B_R$ and $\Omega$
agree up to measure zero, that is, $\Omega=B_R.$ 
This contradicts the choice of $\Omega$ as a domain that is not a geodesic ball. Thus, there is  a single
$\rho_n>0$ as desired. 
\end{proof}

\section{The spherical comparison in dimension two}\label{sec:sphere-two}
In this section, we consider the case of the two-dimensional sphere $\mathbb{S}^2$.
Let $\Omega\subset\mathbb S^2$ be a simply connected Lipschitz domain,
and let $B_R$ be a spherical cap of the same area. In contrast to Section~3-5, 
we allow $0<R<\pi$ and consider the comparison
\begin{equation}\label{eq:s2-comparison}
 \lambda_2\!\left(\Omega;-\alpha\frac{P(B_R)}{P(\Omega)}\right)
 \le \lambda_2(B_R;-\alpha),
 \qquad 0\le\alpha\le\sigma_1(B_R)=\frac{1}{\sin R}.
\end{equation}

For every $0<R<\pi$, the Neumann case of \eqref{eq:s2-comparison},
including rigidity, is due to Provenzano and Savo
\cite[Theorem~1.1]{PS26}. At the Steklov endpoint,
$\sigma_1(B_R)P(B_R)=2\pi$, so \eqref{eq:s2-comparison} is equivalent to
\[
 \sigma_1(\Omega)P(\Omega)\le 2\pi.
\]
For the inequality and the boundary condition in the equality case, see
\cite[Section~5, (16)--(17)]{LL25}. We recall the short deduction of
spherical-cap rigidity in the proof of Lemma~\ref{lem:s2-angular}.
Theorem~\ref{thm:s2-sharp} treats the interior Robin parameters.
On the purely radial branch, the smooth equal-area perturbations in
Section~\ref{subsec:s2-perturb} answer Laugesen's question
\cite[p.~2067]{Lau23}.

\begin{theorem}\label{thm:s2-sharp}
For each \(0<\alpha<\sigma_1(B_R)\), there is a  sharp threshold radius
$R_\alpha\in(\pi/2+\arctan\alpha,\pi)$ such that
\[
 \lambda_{1,1}(B_{R_\alpha},-\alpha)=\lambda_{0,2}(B_{R_\alpha},-\alpha).
\]
Moreover, this radius is the unique minimizer of $R\mapsto\lambda_{0,2}(B_R,-\alpha)$
on $(0,\pi)$. And we have

\begin{enumerate}
\item\label{it:s2-interior}The  inequality \eqref{eq:s2-comparison} holds for every simply connected Lipschitz domain \(\Omega\subset\mathbb S^2\) with \(|\Omega|=|B_R|\) if and only if \(R\le R_\alpha\).  Equality in \eqref{eq:s2-comparison} holds if and only if \(\Omega\) is a spherical cap.

\item
For every $R_\alpha<R<\pi$, there exists a smooth family of simply
connected domains $\Omega_t\subset\mathbb S^2$ with $\Omega_0=B_R$ and
$|\Omega_t|=|B_R|$. For all sufficiently small $t\ne0$,
\[
 \lambda_2\!\left(\Omega_t;-\alpha\frac{P(B_R)}{P(\Omega_t)}\right)
 > \lambda_2(B_R;-\alpha).
\]
\end{enumerate}
\end{theorem}

\begin{corollary}\label{cor:s2-area}
Let $R_\alpha$ be the sharp threshold radius of Theorem~6.1 and set
\[
 R_{\max}=\min_{\alpha>0}R_\alpha .
\]
For $0<R<\pi$, inequality~(6.1) holds for every simply connected Lipschitz
domain $\Omega\subset\mathbb S^2$ of area $|B_R|$ and every
$0\leq\alpha\leq1/\sin R$ if and only if $R\leq R_{\max}$.
\end{corollary}
\subsection{An upper bound by the first angular eigenvalue}

In angular frequency $m$, 
the Rayleigh quotient on $B_R$ for $u(r,\theta) = f(r)Y(\theta)$ is 
\begin{equation}\label{eq:s2-mode}
\mathcal R_{-\alpha}[f(r)Y(\theta)]
=
\frac{\displaystyle\int_0^R
   \left((f')^2+\frac{m^2}{\sin^2 r}f^2\right)\sin r\,dr-\alpha\sin R\, f(R)^2}
      {\displaystyle\int_0^R f^2\sin r\,dr}.
\end{equation}
For any fixed nonzero radial function $f,$
the Rayleigh quotient~\eqref{eq:s2-mode} is strictly increasing in $m$.
By the min--max principle, it follows that $\lambda_{m,1}(B_R,-\alpha)\geq \lambda_{1,1}(B_R,-\alpha)$ for all $m\geq 1$. Since the first Robin eigenfunction is radial, it follows that
\begin{equation}\label{eq:s2-min}
 \lambda_2(B_R;-\alpha)=\min\{\lambda_{0,2}(B_R,-\alpha),\lambda_{1,1}(B_R,-\alpha)\}.
\end{equation}
\begin{lemma}\label{lem:s2-angular-positive}
Let $B_R\subset\mathbb S^2$ be a spherical cap of radius $0<R<\pi$.
Then $\lambda_{1,1}(B_R,-\alpha)>0$ for every
$0\le\alpha<\sigma_1(B_R)$, and
$\lambda_{1,1}(B_R,-\sigma_1(B_R))=0$.
\end{lemma}

\begin{proof}
The first Steklov eigenfunction $h(r)\cos\theta$ corresponding to
$\sigma_1(B_R)$ is also a second Robin eigenfunction with $\lambda_2(B_R;-\sigma_1(B_R))=0$. Since its radial factor $h$ is positive
on $(0,R)$, the Sturm--Liouville oscillation theorem gives
$\lambda_{1,1}(B_R,-\sigma_1(B_R))=0$.

The first eigenvalue in this mode is strictly increasing in the
Robin coefficient.
Consequently $\lambda_{1,1}(B_R,-\alpha)>0$ for $\alpha<\sigma_1(B_R)$.
\end{proof}

\begin{lemma}\label{lem:s2-angular}
For every $0<R<\pi$ and $0\le\alpha\le\sigma_1(B_R)$,
\[
 \lambda_2\!\left(\Omega;-\alpha\frac{P(B_R)}{P(\Omega)}\right)\le\lambda_{1,1}(B_R,-\alpha).
\]
If equality holds, then $\Omega$ is a geodesic ball.
\end{lemma}

\begin{proof}
We use the single-pole construction of Provenzano and Savo \cite{PS26}
in the Robin form of Wang and Wang \cite{WW26}. Fix a conformal map $F:\Omega\to \mathbb{D},$ where $\mathbb D$ is the unit disk.
For
$p\in\Omega$, let $F_p$ be the conformal map
$F_p:\Omega\to\mathbb D$ such that $F_p(p)=0$. Then
$\psi_p=-(2\pi)^{-1}\log|F_p|$ is the Dirichlet Green function with pole
$p$, normalized by $-\Delta \psi_p=\delta_p$. Use the complex-valued test
function
\[
 U_p=h_p(\psi_p)\frac{F_p}{|F_p|},
\]
where $h_p$ is the positive minimizer, normalized by
$\int_\Omega |U_p|^2\,dV_g=1$, of the quotient
\[
 \frac{\displaystyle\int_0^\infty\!\big((h')^2+4\pi^2h^2\big)\,dt
            -\alpha P(B_R)h(0)^2}
      {\displaystyle\int_\Omega h(\psi_p)^2\,dV_g},
 \qquad h\in H^1(0,\infty).
\]
By \cite[Lemma~3.1, (3.6)]{WW26} this is the Robin quotient of the
test function $U_p$. The one-pole comparison
\cite[Theorem~3.2, (3.19)--(3.23)]{WW26} bounds its minimum by
$\lambda_{1,1}(B_R,-\alpha)$.

Let $\phi$ be a positive first Robin eigenfunction on $\Omega$ for  $\lambda_1(\Omega;-\alpha P(B_R)/P(\Omega))$. By \cite[Proposition~6.3 and (6.3)]{WW26}
the function $$\mathcal{A}:p\mapsto\int_\Omega U_p\phi\,dV_g$$ extends continuously to
the boundary. Consider the function \[
\mathcal{B}:\overline{\mathbb{D}}\to \mathbb{C}, \qquad \mathcal{B(\xi)} = \mathcal{A}(F^{-1}(\xi)). 
\]On $F(p)=\xi\in\partial\mathbb D$,  $\mathcal{B}(\xi) = -\xi |\Omega|^{-1/2}\int_\Omega\phi\,dV_g$. Its winding number
about zero is $1$. Hence, by the Brouwer degree theorem, there exists $\xi_0\in\mathbb{D}$, $\mathcal{B}(\xi_0)=0.$ Choose $p_0 = F^{-1}(\xi_0), $ then both real and imaginary parts of
$U_{p_0}$ are orthogonal to $\phi$. Applying \eqref{eq:minmax} to each nonzero component and summing
the resulting inequalities gives $\lambda_2(\Omega;-\gamma )\leq \lambda_{1,1}(B_R,-\alpha)$.

Suppose now that $\alpha<\sigma_1(B_R)$ and equality holds. The one-pole minimum then
equals $\lambda_{1,1}(B_R,-\alpha)>0$. Write $x_p(t)=|\{\psi_p>t\}|$. The Green weight at
the enclosed area $x=x_p(t)$ is $-x_p'(t)$. Equality in the endpoint
comparison of logarithmic derivatives forces this weight to equal
$x(4\pi-x)$ for all $0<x<|\Omega|$ \cite[Lemma~4.3]{WW26}.
By \cite[Proposition~4.1]{WW26}, $\Omega$ is a geodesic disk centered at $p$.

Suppose now that $\alpha=\sigma_1(B_R)$ and equality holds.
Since $\lambda_{1,1}(B_R,-\alpha)=0$, we have
$\lambda_2(\Omega;-2\pi/P(\Omega))=0$.
Thus equality holds in \cite[(16)]{LL25}.
By \cite[(17)]{LL25}, there is a
conformal coordinate $z:\Omega\to\mathbb D$ in which the spherical
metric is $e^{2w}|dz|^2$, with $w\in C(\overline{\mathbb D})$ and
$w=c_0$ on $\partial\mathbb D$, where $e^{c_0}=P(\Omega)/(2\pi)$. The curvature equation gives
\[
 -\Delta(w-c_0)=e^{2c_0}e^{2(w-c_0)}\quad\text{in }\mathbb D,
 \qquad w-c_0=0\quad\text{on }\partial\mathbb D .
\]
The solution is positive in the disk and smooth up to its boundary by
the maximum principle and elliptic regularity. By the symmetry theorem
of Gidas, Ni and Nirenberg \cite[Theorem~1]{GNN79}, $w$ is radial.
With $d=e^{w(0)}/2$, the regular radial solution is
$e^{w(z)}=2d/(1+d^2|z|^2)$, as follows by substitution and uniqueness
for the radial initial value problem. This is the pullback of the round
metric on the cap of radius $2\arctan d$ by stereographic coordinates.
Hence $\Omega$ is a geodesic ball.
\end{proof}

\subsection{The sharp threshold radius}

For $0<R<\pi$ and $\alpha\ge0$, let
\[
 \mu=\mu(R,\alpha)=-\alpha(\alpha+\cot R).
\]
Wang and Wang \cite[Proposition~D.1]{WW26} gave a criterion for $\lambda_{1,1}(B_R,-\alpha)$ and $\lambda_{0,2}(B_R,-\alpha)$ of a spherical
cap to coincide. For fixed \(\alpha>0\), we also need to determine which
of the two is smaller as the radius \(R\) varies.
\begin{lemma}\label{lem:s2-cross}
Let \(0<R<\pi\), \(\alpha\ge0\), Then \(\lambda_{0,2}(B_R,-\alpha)>0\) and
\begin{equation}\label{eq:s2-order}
 \operatorname{sgn}(\lambda_{0,2}-\lambda_{1,1})
 =\operatorname{sgn}(\lambda_{0,2}-\mu).
\end{equation}
\end{lemma}

\begin{proof}
Choose the second radial eigenfunction \(u\) with \(u(0)>0\).
By Sturm-Liouville theory, $u$ has exactly one zero \(r_0\in(0,R)\), and \(u(R)<0\).
On \(B_{r_0}\), $u(r)$ is a positive Dirichlet eigenfunction, so
\(\lambda_{0,2}(B_R,-\alpha)=\lambda_1^D(B_{r_0})>0\). By the radial equation,
\begin{equation}
\label{lemma6.5_radial equation}
    (\sin r\,u')'=-\lambda_{0,2}(B_R,-\alpha)\sin r\,u.
\end{equation}
Thus \(\sin r\,u'\) decreases strictly on \((0,r_0)\) and increases
strictly on \((r_0,R)\). Since its value at \(0\) is zero, and its value at
\(R\) is \(\alpha\sin R\,u(R)\le0\). Hence \(u'<0\) on \((0,R)\).

Following the calculation in \cite[Appendix~D, (D.2)--(D.3)]{WW26},
let \(w=-u'\). Differentiating the equation~\eqref{lemma6.5_radial equation} gives
\[
 -(\sin r\,w')'+\frac{w}{\sin r}
 =\lambda_{0,2}(B_R,-\alpha)\sin r\,w.
\]
At the boundary, the equation~\eqref{lemma6.5_radial equation} and \(u'(R)=\alpha u(R)\) give
\[
 w'(R)-\alpha w(R)
 =(\lambda_{0,2}(B_R,-\alpha)-\mu)u(R).
\]
Let \(g>0\) on \((0,R]\) be the first-angular solution. It satisfies
the same differential equation with eigenvalue \(\lambda_{1,1}(B_R,-\alpha)\)
and boundary condition \(g'(R)=\alpha g(R)\). Then Green's identity gives
\begin{align*}
 (\lambda_{0,2}-\lambda_{1,1})\int_0^R wg\sin r\,dr
 &=\sin R\,[w(R)g'(R)-g(R)w'(R)]\\
 &=(\lambda_{0,2}-\mu)\sin R\,g(R)[-u(R)].
\end{align*}
Since \(w,g>0\)
on \((0,R)\) and \(u(R)<0\), this proves \eqref{eq:s2-order}.
\end{proof}

\begin{lemma}\label{lem:6.6}
For every fixed $\alpha \ge 0$, the second radial eigenvalue $R \mapsto \lambda_{0,2}(B_R,-\alpha)$ is smooth on $(0,\pi)$ and satisfies
\begin{equation}\label{eq:dlambda02-dR}
\frac{\partial }{\partial R}(\lambda_{0,2}(B_R,-\alpha)) 
= \frac{\sin R\, u(R)^2}{\displaystyle\int_0^R u(r)^2 \sin r\,dr}\,(\mu (R,\alpha)- \lambda_{0,2}(B_R,-\alpha)),
\end{equation}
where $u$ is any corresponding radial eigenfunction.
\end{lemma}

\begin{proof}
Let $y(r,\lambda)$ be the regular solution of the initial value problem
\[
-(\sin r\, y')' = \lambda \sin r\, y, \qquad y(0,\lambda) = 1, \qquad y'(0,\lambda) = 0,
\]
which depends smoothly on $(r,\lambda) \in [0,\pi) \times \mathbb{R}$. At $\lambda = \lambda_{0,2}(B_R,-\alpha)$, the Robin boundary condition gives $\partial_r y(R,\lambda) = \alpha y(R,\lambda)$. In particular, $y(R,\lambda) \neq 0$, since otherwise uniqueness for the ODEs at $r = R$ would force $y \equiv 0$, contradicting $y(0,\lambda) = 1$. By continuity, $y(R,\lambda) \neq 0$ in a neighborhood of $(R,\lambda_{0,2}(B_R,-\alpha))$, where we define
\[
m(R,\lambda) = \frac{\partial_R y(R,\lambda)}{y(R,\lambda)}.
\]
Differentiating the radial equation with respect to $\lambda$ and applying Green's identity on $[0,R]$ yields
\[
\partial_\lambda m(R,\lambda)
= \frac{y(R,\lambda)\partial_R\partial_\lambda y(R,\lambda) - \partial_R y(R,\lambda)\partial_\lambda y(R,\lambda)}{y(R,\lambda)^2}
= -\frac{\displaystyle\int_0^R y(r,\lambda)^2 \sin r\,dr}{\sin R\, y(R,\lambda)^2} < 0.
\]
By the implicit function theorem, the equation $m(R,\lambda_{0,2}(B_R,-\alpha)) = \alpha$ defines $\lambda_{0,2}(B_R,-\alpha)$ smoothly in $(R,\alpha)$. Furthermore, the radial equation implies $\partial_R m = -\lambda - \cot R\, m - m^2$ at fixed $\lambda$; evaluating at $\lambda = \lambda_{0,2}(B_R,-\alpha)$ gives $\partial_R m = \mu - \lambda_{0,2}(B_R,-\alpha)$. Implicit differentiation of $m(R,\lambda_{0,2}(B_R,-\alpha)) = \alpha$ at fixed $\alpha$ then yields \eqref{eq:dlambda02-dR}.
\end{proof}

\begin{proof}[Proof of Theorem~\ref{thm:s2-sharp} (1)]
Fix $\alpha > 0$. The function $$R \mapsto \mu(R,\alpha) = -\alpha(\alpha + \cot R)$$ is strictly increasing on $(0,\pi)$, vanishes at $R_0 = \pi/2 + \arctan\alpha$, and $\lim_{R\to \pi} \mu(R,\alpha) = +\infty$. Let\[D(R) = \lambda_{0,2}(B_R,-\alpha) - \mu(R,\alpha).\]By Lemma~\ref{lem:6.6}, we have
\[
D'(R) + \frac{\sin R\, u(R)^2}{\displaystyle\int_0^R u(r)^2 \sin r\,dr}\, D(R) = -\frac{\alpha}{\sin^2 R} < 0,
\]where $u$ is the radial eigenfunction corresponding to $\lambda_{0,2}(B_R,-\alpha)$. In particular, if there exist $R_1\in (0,\pi)$ such that $D(R_1)=0, $ then$$D'(R_1) = -\alpha/\sin^2 R_1 < 0.$$ So $D$ can vanish at most once on $(0,\pi)$. Moreover, $D(R) > 0$ on $(0,R_0]$ since $\lambda_{0,2}(B_R,-\alpha) > 0 \ge \mu$ on the same domain. Together with $\lim_{R\to \pi}D(R) = -\infty,$ thus $D$ has a unique zero $R_\alpha \in (R_0,\pi)$, with $D(R) > 0$ for $R < R_\alpha$ and $D(R) < 0$ for $R > R_\alpha$. By \eqref{eq:dlambda02-dR}, $R_\alpha$ is the unique minimizer of $R \mapsto \lambda_{0,2}(B_R,-\alpha)$ on $(0,\pi)$.

Since $R_\alpha > R_0 > \pi/2$, we have $$\alpha \sin R_\alpha < \alpha \sin R_0 = \frac{\alpha}{\sqrt{1+\alpha^2}} < 1,$$ 
thus, $R_\alpha$ satisfies $\alpha\leq \sigma_1(B_{R_\alpha}) = 1/\sin{R_\alpha}. $
 By Lemma~\ref{lem:s2-cross}, among radii satisfying $0\leq\alpha \sin R \le 1$, we have
\[
\begin{aligned}
 \lambda_{1,1}(B_R,-\alpha)
 &< \lambda_{0,2}(B_R,-\alpha)
 && (R<R_\alpha),\\
 \lambda_{1,1}(B_{R_\alpha},-\alpha)
 &= \lambda_{0,2}(B_{R_\alpha},-\alpha)=\mu
 && (R=R_\alpha),\\
 \lambda_{0,2}(B_R,-\alpha)&< \lambda_{1,1}(B_R,-\alpha)
 && (R>R_\alpha).
\end{aligned}
\]

Suppose $0<\alpha<\sigma_1(B_R)$ and $R\le R_\alpha$. The ordering
above and \eqref{eq:s2-min} give
$\lambda_2(B_R;-\alpha)=\lambda_{1,1}(B_R,-\alpha)$, including
when $R=R_\alpha$. Lemma~\ref{lem:s2-angular} now yields
\eqref{eq:s2-comparison} and its equality characterization in the asserted range.

At the radius $R = R_\alpha$, we have $$\frac{\partial D}{\partial R} = \frac{\partial(\lambda_{0,2} - \mu)}{\partial R} = -\alpha/\sin^2 R_\alpha < 0,$$ so $R_\alpha$ depends continuously on $\alpha > 0$ by the implicit function theorem. The lower bound $R_\alpha > \pi/2 + \arctan\alpha$ immediately implies $\lim_{\alpha \to +\infty} R_\alpha = \pi$. On the other hand, if $\alpha_j \downarrow 0$ and $R_{\alpha_j} \to R_* < \pi$. Since $\lambda_{0,2}(B_{R_{\alpha_j}}, -\alpha_j) = \mu(R_{\alpha_j}, \alpha_j)$,  we have $\lambda_{0,2}(B_{R_*}, 0) = 0$ by continuity, contradicting Lemma~\ref{lem:s2-cross}. Hence $\lim_{\alpha \to 0^+} R_\alpha = \pi$. The necessity of $R\leq R_\alpha$ in part~(1) follows from the perturbation constructed in Section~6.3.
\end{proof}
\subsection{Equal-area perturbations of the cap}\label{subsec:s2-perturb}
In this subsection we prove part~\textup{(2)} of
Theorem~\ref{thm:s2-sharp}, which is also part~(2) of Theorem~1.6. We construct the counterexamples by
displacing the center of $B_R$ and then doubling the angular variable
in the polar equation of the boundary.

\begin{theorem}\label{thm:s2-counterexample}
Fix $\alpha>0$, and let $R_\alpha$ be the sharp threshold radius in
Theorem~\ref{thm:s2-sharp}. For every $R_\alpha<R<\pi$, there
exist $\varepsilon>0$ and a smooth family of simply connected domains
$\Omega_t\subset\mathbb S^2$, $|t|<\varepsilon$, such that
$\Omega_0=B_R$ and $|\Omega_t|=|B_R|$ for every $|t|<\varepsilon$.
Moreover, for every $0<|t|<\varepsilon$,
\[
 \lambda_2\!\left(\Omega_t;-\alpha\frac{P(B_R)}{P(\Omega_t)}\right)
 > \lambda_2(B_R;-\alpha).
\]
\end{theorem}

Suppose that $\alpha>0$ and $R>R_\alpha$. Then $\lambda_{0,2}(B_R,-\alpha)<\lambda_{1,1}(B_R,-\alpha)$, so the second Robin eigenvalue of $B_R$ is simple. Let $u=u(r)$ be its second radial eigenfunction, normalized by $\int_{B_R}u^2\,dV_g=1$.

Translate the center of $B_R$ a distance $|t|$ along a fixed geodesic. In polar coordinates about the original center, the boundary of the resulting cap is the graph $r=r_t(\theta)$,
where
\[
 \cos R=\cos r_t(\theta)\cos t
       +\sin r_t(\theta)\sin t\cos\theta .
\]
For small $|t|$ this gives $r_t(\theta)=R+t\cos\theta+O(t^2)$
in $C^2$. For $m=1,2$ put
\[
 \Omega_m(t)=\{(r,\theta):0\le r<r_t(m\theta)\}.
 \]
\begin{lemma}\label{lem:s2-radial-integrals}
For  every continuous function
$F(r)$, 
\[
 \int_{\Omega_1(t)} F(r)\,dV_g
 =
 \int_{\Omega_2(t)} F(r)\,dV_g.
\]
In particular,
$
 |\Omega_1(t)|=|\Omega_2(t)|=|B_R|.
$
\end{lemma}

\begin{proof}
Let $\Phi(s)=\int_0^s F(r)\sin r\,dr$. Since $r_t(\theta)$ is $2\pi$-periodic, we obtain
\[
 \int_{\Omega_m(t)} F(r)\,dV_g
 =
 \int_0^{2\pi}\Phi\bigl(r_t(m\theta)\bigr)\,d\theta
 =
 \frac{1}{m}\int_0^{2\pi m}\Phi\bigl(r_t(\varphi)\bigr)d \varphi
 =
 \int_0^{2\pi}\Phi\bigl(r_t(\varphi)\bigr)\,d\varphi.
\]
The right-hand side is independent of $m$, which proves this Lemma.
Taking $F\equiv1$ gives $|\Omega_2(t)|=|\Omega_1(t)|$.
By construction, $\Omega_1(t)$ is the image of $B_R$ under a rotation
of $\mathbb S^2$. Since rotations preserve spherical area,
$|\Omega_1(t)|=|B_R|$, as claimed.
\end{proof}
Let
\[
 L_m(t)=\lambda_2\!\left(\Omega_m(t);
              -\alpha\frac{P(B_R)}{P(\Omega_m(t))}\right).
\]
Since $\Omega_1(t)$ is a rotated copy of $B_R$, we have
$
 L_1(t)=\lambda_2(B_R;-\alpha)=\lambda_{0,2}(B_R,-\alpha)$ for all sufficiently small $|t|$.

For $m=1,2$, let $f_m$ be the regular solution of the angular equation at $\lambda=\lambda_{0,2}(B_R,-\alpha)$ 
\[
 -(\sin r\,f_m')'+\frac{m^2}{\sin r}f_m
 =\lambda_{0,2}(B_R,-\alpha)\sin r\,f_m,\qquad f_m(R)=1.
\]
Consider
\[
 E_m(f)=\int_0^R
 \left((f')^2+\frac{m^2}{\sin^2 r}f^2-\lambda_{0,2}(B_R,-\alpha)f^2\right)
 \sin r\,dr.
\]
Multiplying the equation  of $f_m$ by $f_m$ and integrating by parts gives
\[
 E_m(f_m)=\sin R\,f_m'(R).
\]
Evaluating the Rayleigh quotient at $f_1$ yields
\[
 \sin R\,\bigl(f_1'(R)-\alpha\bigr)
 \ge (\lambda_{1,1}(B_R,-\alpha)-\lambda_{0,2}(B_R,-\alpha))\int_0^R f_1^2\sin r\,dr>0.
\]
Moreover, $E_1(f_1)\le E_1(f_2)<E_2(f_2)$. It follows that
\[
 f_2'(R)>f_1'(R)>\alpha.
\]

Recall that $u=u(r)$ is the eigenfunction corresponding to $\lambda_{0,2}(B_R,-\alpha)$, the radial equation for $u$ is
\[
 u''+\cot r\,u'+\lambda_{0,2}(B_R,-\alpha)u=0.
\]
Differentiating with respect to $r$ shows that $v=u'$ satisfies
\[
 -(\sin r\,v')'+\frac{1}{\sin r}v=\lambda_{0,2}(B_R,-\alpha)\sin r\,v.
\]
Since $u$ is smooth and radial at the center, $u'(r)=O(r)$ as
$r\downarrow0$, so $u'$ is a regular solution of the degree-one
equation. Moreover, $u(R)\ne0$, since otherwise the Robin condition
would give $u(R)=u'(R)=0$, forcing $u\equiv0$ by uniqueness for ODEs. As $\alpha>0$, we have $u'(R)=\alpha u(R)\ne0$.
Thus $u'/u'(R)$ and $f_1$ are regular solutions of the same equation
with boundary value one at $R$. By uniqueness,
\[
 u'(r)=u'(R)f_1(r).
\]
Differentiating at $r=R$ and recalling that $f_1'(R)>\alpha$, we obtain
\begin{equation}\label{eq:s2-perturb-k}
 k:=\alpha u'(R)-u''(R)
   =\bigl(\alpha-f_1'(R)\bigr)u'(R)\ne0.
\end{equation}

For $m=1,2$, write
\[
 \gamma_m(t)=\alpha\frac{P(B_R)}{P(\Omega_m(t))}.
\]
The boundary of $\Omega_m(t)$ is the graph
$r=r_t(m\theta)=R+t\cos(m\theta)+O(t^2)$, so its normal velocity
at $t=0$ is $\cos(m\theta)$.

\begin{lemma}\label{lem:s2-eigenfunction-variation}
For $m=1,2$, the eigenvalue $L_m(t)$ depends smoothly on $t$ near
zero and satisfies $L_m'(0)=0$. The corresponding $L^2$-normalized
eigenfunction $u_{m,t}$ can be chosen smoothly after pullback to $B_R$,
with $u_{m,0}=u$. Its derivative at fixed spatial points is
\[
 w_m(r,\theta)
 :=\left.\frac{\partial}{\partial t}u_{m,t}(r,\theta)\right|_{t=0}
 =\frac{k}{f_m'(R)-\alpha}\,f_m(r)\cos(m\theta)
 \qquad (0<r<R).
\]
\end{lemma}

\begin{proof}
Fix $m$ and put $\rho_t(\theta)=r_t(m\theta)$. Choose a smooth function
$\chi$ on $[0,R]$ that vanishes near $0$ and equals one near $R$. For
all sufficiently small $|t|$, the map
\[
 T_t(r,\theta)
 =\bigl(r+\chi(r)(\rho_t(\theta)-R),\theta\bigr)
\]
is a diffeomorphism from $B_R$ onto $\Omega_m(t)$. Indeed, it is the
identity near the center, maps $r=R$ onto $r=\rho_t(\theta)$, and its
radial component has derivative $1+O(t)>0$ with respect to $r$.
Pulling the Robin and mass forms back by $T_t$ gives forms on
$H^1(B_R)$ that depend smoothly on $t$. By the trace inequality,
adding a sufficiently large fixed multiple of the mass form makes
the Robin forms uniformly coercive for small $|t|$.

At $t=0$, the eigenvalue $\lambda_{0,2}(B_R,-\alpha)$ is simple. The linearized
eigenvalue equation is therefore invertible on the $L^2(B_R)$-orthogonal
complement of $u$, and the normalization determines the component
along $u$. The implicit function theorem applied to the eigenvalue
equation and the normalization gives a smooth branch
$(L_m(t),u_{m,t}\circ T_t)$ through $(\lambda_{0,2}(B_R,-\alpha),u)$. The spectral
gap at $t=0$ ensures that this branch remains the second eigenvalue
for small $|t|$. Elliptic regularity for the pulled-back problem gives
the boundary regularity needed below.

The equation defining the rotated cap gives
$r_{-t}(\varphi)=r_t(\varphi+\pi)$. Hence rotation about the original
center through the angle $\pi/m$ carries $\Omega_m(t)$ onto
$\Omega_m(-t)$. Both the perimeter and the Robin eigenvalue are
preserved by this rotation. Thus $\gamma_m(t)$ and $L_m(t)$ are even, and
\[
 \gamma_m(0)=\alpha,\qquad \gamma_m'(0)=0,\qquad L_m'(0)=0.
\]

Let $w_m$ denote the derivative of $u_{m,t}$ at fixed spatial points.
For each interior point of $B_R$, differentiating
$-\Delta u_{m,t}=L_m(t)u_{m,t}$ at $t=0$ gives
\[
 (-\Delta-\lambda_{0,2}(B_R,-\alpha))w_m=L_m'(0)u=0.
\]
On the moving boundary, the chain rule gives
\[
 \left.\frac{d}{dt}u_{m,t}(\rho_t(\theta),\theta)\right|_{t=0}
 =w_m(R,\theta)+u'(R)\cos(m\theta).
\]
Here the boundary value of $w_m$ is understood by taking the trace
after pullback by $T_t$.

To differentiate the normal derivative, recall that on the graph
$r=\rho_t(\theta)$ the spherical metric gives
\[
 \partial_{\nu_t}v
 =
 \frac{\displaystyle
       \partial_r v-\frac{\partial_\theta\rho_t}{\sin^2\rho_t}
                         \partial_\theta v}
      {\displaystyle
       \sqrt{1+\frac{(\partial_\theta\rho_t)^2}{\sin^2\rho_t}}},
 \qquad r=\rho_t(\theta).
\]
Since $\partial_\theta\rho_t=O(t)$ and $\partial_\theta u=0$, the
angular term and the denominator have zero first variation when this
formula is applied to $u_{m,t}$. Consequently,
\[
 \left.\frac{d}{dt}
 \partial_{\nu_t}u_{m,t}(\rho_t(\theta),\theta)\right|_{t=0}
 =\partial_r w_m(R,\theta)+u''(R)\cos(m\theta).
\]
Differentiating $\partial_{\nu_t}u_{m,t}=\gamma_m(t)u_{m,t}$ and using
$\gamma_m'(0)=0$, we obtain
\[
 (\partial_r-\alpha)w_m
 =\bigl(\alpha u'(R)-u''(R)\bigr)\cos(m\theta)
 =k\cos(m\theta)
 \qquad\text{on }\partial B_R.
\]
Finally, differentiating the normalization in polar coordinates gives
\[
 0=\left.\frac{d}{dt}\int_{\Omega_m(t)}u_{m,t}^2\,dV_g\right|_{t=0}
 =2\int_{B_R}u w_m\,dV_g
  +u(R)^2\sin R\int_0^{2\pi}\cos(m\theta)\,d\theta.
\]
The last integral vanishes, so $w_m$ is orthogonal to $u$.

By the defining equation for $f_m$, the function $f_m(r)\cos(m\theta)$
satisfies
\[
 (-\Delta-\lambda_{0,2}(B_R,-\alpha))\bigl(f_m(r)\cos(m\theta)\bigr)=0
 \qquad\text{in }B_R.
\]
Since $f_m(R)=1$, its Robin boundary value is
\[
 (\partial_r-\alpha)\bigl(f_m(r)\cos(m\theta)\bigr)
 =\bigl(f_m'(R)-\alpha\bigr)\cos(m\theta)
 \qquad\text{on }\partial B_R.
\]
As $f_m'(R)>\alpha$, multiplication by $k/(f_m'(R)-\alpha)$ gives
the required boundary data. The resulting function is orthogonal to
$u$ because $u$ is radial and $\cos(m\theta)$ has mean zero. Its
difference from $w_m$ therefore satisfies the homogeneous Robin
eigenvalue problem at $\lambda_{0,2}(B_R,-\alpha)$ and is orthogonal to $u$.
Simplicity of $\lambda_{0,2}(B_R,-\alpha)$ forces this difference to vanish.
\end{proof}

\begin{lemma}\label{lem:s2-perturb-comparison}
As $t\to0$,
\[
 L_2(t)-L_1(t)
 =\pi\sin R\,k^2
  \left(\frac{1}{f_1'(R)-\alpha}
       -\frac{1}{f_2'(R)-\alpha}\right)t^2+O(t^3).
\]
\end{lemma}

\begin{proof}
Extend $u$ across $r=R$ by its radial equation, so that
$-\Delta u=\lambda_{0,2}(B_R,-\alpha)u$ throughout $\Omega_m(t)$ for small $|t|$.
We first compute the error in its Robin boundary condition on
$\partial\Omega_m(t)$. Since $u$ is radial and
$\rho_t=R+t\cos(m\theta)+O(t^2)$, the normal derivative formula
above gives
\[
 \partial_{\nu_t}u
 =u'(R)+t u''(R)\cos(m\theta)+O(t^2).
\]
Also, $\gamma_m(t)=\alpha+O(t^2)$, and hence
\[
 \gamma_m(t)u(\rho_t)
 =\alpha u(R)+t\alpha u'(R)\cos(m\theta)+O(t^2).
\]
Using $u'(R)=\alpha u(R)$ and \eqref{eq:s2-perturb-k}, we find
\[
 \partial_{\nu_t}u-\gamma_m(t)u=-t k\cos(m\theta)+O(t^2)
 \qquad\text{on }\partial\Omega_m(t).
\]
On the same boundary graph, smooth dependence after pullback gives
\[
 \begin{aligned}
 u_{m,t}(\rho_t(\theta),\theta)
 &=u(R)+t\bigl(w_m(R,\theta)+u'(R)\cos(m\theta)\bigr)+O(t^2),\\
 u(\rho_t(\theta))
 &=u(R)+t u'(R)\cos(m\theta)+O(t^2).
 \end{aligned}
\]
The terms due to the displacement of the boundary cancel upon
subtraction. Thus
\[
 (u_{m,t}-u)|_{\partial\Omega_m(t)}
 =t w_m(R,\theta)+O(t^2)
 \quad\text{in }L^2(d\theta).
\]

Applying Green's identity to $u_{m,t}$ and $u$ and using the Robin
condition for $u_{m,t}$, we obtain
\[
 \bigl(L_m(t)-\lambda_{0,2}(B_R,-\alpha)\bigr)\int_{\Omega_m(t)}u_{m,t}u\,dV_g
 =
 \int_{\partial\Omega_m(t)}
 \bigl(\partial_{\nu_t}u-\gamma_m(t)u\bigr)u_{m,t}\,dS_g.
\]
Write $u_{m,t}=u+(u_{m,t}-u)$ on the right. Integration by parts
shows that the contribution from $u$ is
\[
 J_m(t):=
 \int_{\Omega_m(t)}\bigl(|\nabla u|_g^2-\lambda_{0,2}(B_R,-\alpha)u^2\bigr)\,dV_g
 -\alpha P(B_R)
  \frac{\displaystyle\int_{\partial\Omega_m(t)}u^2\,dS_g}
       {P(\Omega_m(t))}.
\]
For the remaining contribution, Lemma~\ref{lem:s2-eigenfunction-variation}
gives $w_m(R,\theta)=k\cos(m\theta)/(f_m'(R)-\alpha)$. Combining the
two boundary expansions with $dS_g=(\sin R+O(t))\,d\theta$ yields
\[
 \begin{aligned}
 &\int_{\partial\Omega_m(t)}
 \bigl(\partial_{\nu_t}u-\gamma_m(t)u\bigr)(u_{m,t}-u)\,dS_g\\
 &\qquad
 =-\frac{\sin R\,k^2}{f_m'(R)-\alpha}\,t^2
   \int_0^{2\pi}\cos^2(m\theta)\,d\theta+O(t^3)
 =-\frac{\pi\sin R\,k^2}{f_m'(R)-\alpha}\,t^2+O(t^3).
 \end{aligned}
\]
On the left-hand side of Green's identity, the normalization at
$t=0$ and smooth dependence give
$\int_{\Omega_m(t)}u_{m,t}u\,dV_g=1+O(t)$. Since $L_m'(0)=0$,
we also have $L_m(t)-\lambda_{0,2}(B_R,-\alpha)=O(t^2)$. Replacing the integral
by one therefore introduces an error of order $O(t^3)$. We conclude
that
\begin{equation}\label{eq:s2-perturb-expansion}
 L_m(t)-\lambda_{0,2}(B_R,-\alpha)
 =J_m(t)-\frac{\pi\sin R\,k^2}{f_m'(R)-\alpha}\,t^2+O(t^3).
\end{equation}

It remains to compare $J_1(t)$ and $J_2(t)$. Their volume terms agree
exactly by Lemma~\ref{lem:s2-radial-integrals}, since
$|\nabla u|_g^2-\lambda_{0,2}(B_R,-\alpha)u^2$ is radial. For the boundary terms,
the change of variable $\varphi=m\theta$ and the $2\pi$-periodicity
of $r_t$ give
\[
 \frac{\displaystyle\int_{\partial\Omega_m(t)}u^2\,dS_g}
      {P(\Omega_m(t))}
 =\int_0^{2\pi}u(r_t(\varphi))^2 q_m(\varphi)\,d\varphi,
\]
where
\[
 \sigma_m(\varphi)
 =\sqrt{\sin^2 r_t(\varphi)+m^2r_t'(\varphi)^2},
 \qquad
 q_m(\varphi)
 =\frac{\sigma_m(\varphi)}
        {\displaystyle\int_0^{2\pi}\sigma_m(\psi)\,d\psi}.
\]
Since $r_t'=O(t)$ and $\sigma_m\to\sin R>0$ uniformly,
\[
 \sigma_2-\sigma_1
 =\frac{3(r_t')^2}{\sigma_2+\sigma_1}=O(t^2)
\]
uniformly in $\varphi$. The normalizing integrals are bounded away
from zero, so $q_2-q_1=O(t^2)$ uniformly as well. Moreover, both
densities integrate to one. We may therefore subtract the constant
$u(R)^2$ when taking the difference of the two boundary averages:
\[
 \begin{aligned}
 \int_0^{2\pi}u(r_t(\varphi))^2(q_2-q_1)\,d\varphi
 &=
 \int_0^{2\pi}
 \bigl(u(r_t(\varphi))^2-u(R)^2\bigr)(q_2-q_1)\,d\varphi\\
 &=O(t^3),
 \end{aligned}
\]
because $r_t-R=O(t)$ uniformly. Thus $J_2(t)-J_1(t)=O(t^3)$.
Subtracting \eqref{eq:s2-perturb-expansion} for $m=1$ from the same
formula for $m=2$ proves the lemma.
\end{proof}

Since $\Omega_1(t)$ is a rotated copy of $B_R$, we have
$L_1(t)=\lambda_2(B_R;-\alpha)=\lambda_{0,2}(B_R,-\alpha)$ for all sufficiently
small $|t|$. By \eqref{eq:s2-perturb-k} and
$f_2'(R)>f_1'(R)>\alpha$, the coefficient of $t^2$ in
Lemma~\ref{lem:s2-perturb-comparison} is strictly positive. Hence,
for all sufficiently small $t\ne0$,
\[
 \lambda_2\!\left(\Omega_2(t);
       -\alpha\frac{P(B_R)}{P(\Omega_2(t))}\right)
 >\lambda_2(B_R;-\alpha).
\]
By Lemma~\ref{lem:s2-radial-integrals}, $|\Omega_2(t)|=|B_R|$.
The domains $\Omega_2(t)$ are smooth and simply connected, and their
boundaries converge to $\partial B_R$ in $C^\infty$ as $t\to0$.
Taking \(\Omega_t=\Omega_2(t)\) proves Theorem~6.7 and hence part~(2) of Theorem~6.1.

\section{Robin and Steklov comparisons}\label{sec:robin-steklov-comparisons}

Let \(B_R\) be a geodesic ball of the same volume as \(\Omega\).
Combining Theorems~\ref{thm:main K<0} and~\ref{thm:spherical} with the isoperimetric inequality
\(P(B_R)\le P(\Omega)\) gives the following Robin comparisons.

\begin{corollary}\label{cor:robin-perimeter-comparisons}
Under the hypotheses of  Theorems~\ref{thm:main K<0} or~\ref{thm:spherical}, let
\(0\le\alpha\le\sigma_1(B_R)\) and set \(t=-\alpha P(B_R)^{1/(n-1)}\).
Then
\begin{align*}
  \lambda_2(\Omega;-\alpha)
    &\le \lambda_2(B_R;-\alpha),\\
  \lambda_2\!\left(\Omega;\frac{t}{P(\Omega)^{1/(n-1)}}\right)
    &\le \lambda_2\!\left(B_R;\frac{t}{P(B_R)^{1/(n-1)}}\right).
\end{align*}
Equality in either inequality holds if and only if \(\Omega\) is a geodesic ball.

In \(\mathbb R^n\), for each \(t\in[-(n\omega_n)^{1/(n-1)},0]\), the scale-invariant functional
\[
  |\Omega|^{2/n}\lambda_2\!\left(\Omega;\frac{t}{P(\Omega)^{1/(n-1)}}\right)
\]
is only maximized among bounded connected outward-minimizing Lipschitz domains
precisely by balls of arbitrary radius.
\end{corollary}

At the endpoint \(\alpha=\sigma_1(B_R)\), Theorems~\ref{thm:main K<0} and~\ref{thm:spherical} give the
corresponding comparison for the first positive Steklov eigenvalue.

\begin{corollary}\label{cor:steklov-perimeter-comparison}
Under the hypotheses of Theorems~\ref{thm:main K<0} or~\ref{thm:spherical},
\[
  P(\Omega)\sigma_1(\Omega)\le P(B_R)\sigma_1(B_R),
\]
with equality if and only if \(\Omega\) is a geodesic ball.
\end{corollary}

\section*{ACKNOWLEDGEMENTS}
The authors wish to express their sincere gratitude to Professors Pedro Freitas and Richard S. Laugesen for their interest in this work and for helpful discussions.

The authors acknowledge the use of AI to assist with English-language editing,
manuscript polishing, and preliminary exploration of mathematical proofs. The authors
take full responsibility for all mathematical content, arguments, and the final version of
the manuscript.

\end{document}